\documentclass[11pt]{article}

\usepackage[a4paper,margin=1in]{geometry}
\usepackage{setspace}
\usepackage{amsmath,amssymb,amsfonts,amsthm}
\numberwithin{equation}{section}
\usepackage{mathtools}
\usepackage{mathrsfs}
\usepackage{bm}
\usepackage{microtype}

\usepackage{indentfirst}
\usepackage[numbers,sort&compress]{natbib}
\usepackage[colorlinks=true,
linkcolor=blue,
citecolor=blue,
urlcolor=blue]{hyperref}
\usepackage{graphicx}
\usepackage{booktabs}
\usepackage{caption}

\usepackage{enumitem}

\theoremstyle{plain}
\newtheorem{theorem}{Theorem}[section]
\newtheorem{lemma}[theorem]{Lemma}

\newtheorem{corollary}[theorem]{Corollary}

\theoremstyle{definition}

\theoremstyle{remark}
\newtheorem{remark}[theorem]{Remark}

\allowdisplaybreaks[2]

\title{\bfseries The $L_p$ fractional affine Minkowski problem}

\author{Yifan Gong\thanks{Corresponding author. E-mail address: gong\_yifan@shu.edu.cn}\\[4pt]
\small Department of Mathematics, Shanghai University,\\
\small 99 Shangda Rd, Shanghai 200444, China}

\date{}

\begin{document}

\maketitle

\begin{abstract}
	The fractional integral affine surface areas form a family of affine invariant geometric functionals constructed from radial mean bodies. By establishing a two-sided variational formula for the fractional integral affine surface areas, Xi and Zhao introduced the fractional affine area measures and further defined their $L_p$ versions. In the $L_p$ Brunn--Minkowski theory, the problem of prescribing the $L_p$ fractional affine area measures is called the $L_p$ fractional affine Minkowski problem, which reduces to the fractional affine Minkowski problem when $p=1$. For any $0\neq q>-1$, this article establishes existence results for the $L_p$ fractional affine Minkowski problem when $p>1$ and for even measures when $0<p<1$.
\end{abstract}


\medskip


\section{Introduction}

Geometric functionals and geometric measures are fundamental objects in convex geometric analysis, while the isoperimetric problem and the Minkowski problem are two central themes in this field \cite{GuanMaZhou2006,ChordMeasures}. The classical isoperimetric inequality asserts that Euclidean balls minimize surface area among all convex bodies of fixed volume \cite{JEMS}. The classical Minkowski problem asks under what conditions a finite Borel measure on the unit sphere can be represented as the surface area measure of a convex body \cite{Lp1}. Variational formulas reveal the connection between these two types of problems. For example, the first variation of the volume functional can be represented by the surface area measure \cite{ChordMeasures}.

At the beginning of the twentieth century, Minkowski posed the following problem: Given unit vectors and positive numbers, does there exist a polytope whose facets have exactly these vectors as their outer unit normals and the corresponding positive numbers as their areas \cite{LC1}? In 1939, Aleksandrov extended this problem from polytopes to general convex bodies through the surface area measure and established a variational formula for the volume functional \cite{LC2}. If the prescribed measure has a positive continuous density, the Minkowski problem is closely related to the prescribed Gauss curvature problem, whose corresponding equation is a Monge-Amp\`ere equation on the unit sphere \cite{Lp1}. The works of Minkowski, Aleksandrov, Cheng--Yau, Pogorelov, Caffarelli, and others have contributed to the development of the theory concerning the existence, uniqueness, and regularity of solutions to this problem \cite{LC2,LC5,LC6,LC7,LC3,LC1,LC4}.

In the classical Brunn--Minkowski theory, both volume and surface area are special cases of quermassintegrals \cite{S}. Besides volume, the first variations of the other quermassintegrals can also be represented by the corresponding area measures \cite{AffineDual2025,ChordMeasures}. For example, the right derivative of surface area with respect to Minkowski addition is represented by the area measure $S_{n-2}(K,\cdot)$ \cite{S}. Minkowski problems for other area measures are known as Christoffel--Minkowski problems \cite{GuanMa2003,GuanMaZhou2006}. However, in contrast to the case of volume, the two-sided derivatives of other quermassintegrals along Wulff shape perturbations do not necessarily exist. For example, for any full-dimensional convex polytope $P$, if $g\equiv1$, then the surface area of $[h_P+tg]$ (see \eqref{eq:2-7}) has different left and right derivatives at $t=0$. Thus, the corresponding Minkowski problems are difficult to study directly using Aleksandrov's variational method \cite{JEMS}. For $n>3$, the Minkowski problem for $S_{n-2}(K,\cdot)$ remains open in general, although significant progress has been made using PDE methods \cite{GuanGuan2002,GuanMa2003,GuanMaZhou2006,GuanLiLi2012}.

The above variational difficulties motivate the study of chord integrals, a family of integral geometric invariants. For a convex body $K\subset\mathbb R^n$ and $q\ge0$, define its $q$-th chord integral by
$$
I_q(K)=\int_{\mathcal L^n}|K\cap\ell|^q\,d\ell,
$$
where $\mathcal L^n$ denotes the affine Grassmannian of all lines in $\mathbb R^n$, endowed with the normalized Haar measure \cite{ChordMeasures}. Lutwak, Xi, Yang, and Zhang proved that, for $q>0$, the chord integral $I_q$ has a two-sided first variation along Wulff shape perturbations, and introduced the $q$-th chord measure $F_q(K,\cdot)$ \cite{ChordMeasures}. In particular, if $q=1$, then $I_1(K)=V(K)$ and $F_1(K,\cdot)=S_{n-1}(K,\cdot)$; if $q=0$, then $I_0(K)$ and $F_0(K,\cdot)$ are constant multiples of the surface area $S(K)$ and the $(n-2)$-nd area measure $S_{n-2}(K,\cdot)$, respectively \cite{ChordMeasures}. Thus, chord measures bring the classical Minkowski problem and the Christoffel--Minkowski problem into a unified framework.

Unlike volume, surface area is not generally invariant under $\mathrm{SL}(n)$. The Cauchy projection formula expresses the surface area of a convex body by integrating the $(n-1)$-dimensional volumes of its orthogonal projections onto $u^\perp$ over $u \in S^{n-1}$, up to a dimensional constant. We obtain the integral affine surface area $\Phi(K)$ by replacing the $L_1$ mean with the $L_{-n}$ mean in the Cauchy projection formula. This functional is invariant under $\mathrm{SL}(n)$. Moreover, the integral affine surface area can also be represented by $\Phi(K)=V(\Pi^*K)^{-1/n}$, where $\Pi^*K$ denotes the polar projection body of $K$ \cite{JEMS}. The integral affine surface area is one of the affine quermassintegrals introduced by Lutwak \cite{Lutwak1984}, and the affine isoperimetric conjecture for this family of functionals was later resolved by Milman and Yehudayoff \cite{MilmanYehudayoff2023}. For the integral affine surface area $\Phi(K)$, the classical Petty projection inequality shows that ellipsoids minimize $\Phi(K)$ among all convex bodies of fixed volume \cite{JEMS}.

The integral affine surface area can also be recovered from radial mean bodies \cite{JEMS}. Gardner and Zhang introduced the radial $q$-th mean body $R_qK$, whose radial function in each direction is given by the $L_q$ mean of the radial distances measured from points in $K$ along that direction \cite{GardnerZhang1998}. For any $0\neq q>-1$, define the $q$-th normalized radial mean body by
$$
S_qK:=\big((q+1)V(K)\big)^{1/q}R_qK.
$$
Note that $S_q$ is $\mathrm{SL}(n)$-equivariant, that is, $S_q(\phi K)=\phi S_qK$ for every $\phi\in\mathrm{SL}(n)$. Thus, the $q$-th fractional integral affine surface area is defined by $\Phi_q(K):=V(S_qK)^{q/n}$. The functional $\Phi_q$ is translation invariant, $\mathrm{SL}(n)$-invariant, and homogeneous of degree $n+q$ in $K$. As $q\to-1^+$, the radial function of $S_qK$ converges uniformly to that of the polar projection body $\Pi^*K$, and consequently $\Phi_q(K)$ converges to $\Phi(K)$ \cite{JEMS}. The study of radial mean bodies also involves a series of affine isoperimetric inequalities. The results of Gardner and Zhang, as well as Haddad and Ludwig, encompass the classical Rogers--Shephard inequality and Zhang's projection inequality \cite{GardnerZhang1998,HaddadLudwig2025,RogersShephard1957,RogersShephard1958,Zhang1991}.

For any $0\neq q>-1$, Xi and Zhao proved that $\Phi_q$ has a two-sided derivative along Wulff shape perturbations and established the corresponding variational formula, thereby introducing the $q$-th fractional affine area measure $F_q^{(a)}(K,\cdot)$ \cite[Theorem~1.1 and Definition~3.1]{JEMS}. For $-1<q<0$, the term $\rho_{K,z}(u)^q$ in the definition (see \eqref{eq:2-16} and \eqref{eq:2-20}) may become unbounded as $\rho_{K,z}(u)\to0^+$. Nevertheless, for any $0\neq q>-1$, $F_q^{(a)}(K,\cdot)$ is still a finite Borel measure on $S^{n-1}$ \cite[Corollaries~3.4 and 3.5]{JEMS}. Moreover, $F_q^{(a)}(K,\cdot)$ is homogeneous of degree $\frac{n(n+q)}q-1$ in $K$, is translation invariant, and has its centroid at the origin \cite[Section~3]{JEMS}. If the boundary of $K$ is of class $C^2$ and has positive Gauss curvature everywhere, then $F_q^{(a)}(K,\cdot)$ converges setwise to the affine area measure $S_{n-2}^{(a)}(K,\cdot)$ as $q\to-1^+$ \cite[Theorem~4.10]{JEMS}. The latter measure is related to the first variation of the integral affine surface area $\Phi(K)$.

The fractional affine Minkowski problem asks under what conditions a given finite Borel measure $\mu$ on $S^{n-1}$ can be represented as $F_q^{(a)}(K,\cdot)$ for some convex body $K$. Xi and Zhao proved that, for any $0\neq q>-1$, there exists a convex body $K$ such that $F_q^{(a)}(K,\cdot)=\mu$ if and only if $\mu$ is not concentrated on any subsphere and satisfies the centroid condition $\int_{S^{n-1}}v\,d\mu(v)=o$ \cite[Theorem~1.2]{JEMS}. Similar variational methods have also been used to construct affine dual curvature measures and centro-section measures and to study the corresponding Minkowski problems \cite{AffineDual2025,CentroSection2026}.

In the 1990s, Lutwak initiated the $L_p$ Brunn--Minkowski theory through two foundational works and introduced the $L_p$ mixed volume and the $L_p$ surface area measure \cite{F48,F49,JEMS}. For any $p\in\mathbb R$ and a convex body $K$ containing the origin in its interior, its $L_p$ surface area measure $S_{p,n-1}(K,\cdot)$ is defined by
$$
dS_{p,n-1}(K,v) := h_K(v)^{1-p}\,dS_{n-1}(K,v),\quad \text{for every}\quad v\in S^{n-1}.
$$
In particular, if $p=1$, then $S_{1,n-1}(K,\cdot)=S_{n-1}(K,\cdot)$, and no restriction on the position of the origin relative to $K$ is required. If $p<1$, this definition can also be extended to convex bodies containing the origin. The corresponding $L_p$ Minkowski problem has since been extensively studied, and its existence results vary with the value of $p$ \cite{ChouWang2006,F48,F49,SharpAffineLpSobolev2002,F52}. For $p>1$, existence results have been established for finite Borel measures that are not concentrated in any closed hemisphere. In particular, if $p=n$, one needs to impose volume normalization, whereas if $1<p<n$, the origin may lie on the boundary of the solution convex body \cite{L28}. For $0<p<1$, Zhu established necessary and sufficient conditions for discrete measures, and Chen-Li-Zhu further established existence results for finite Borel measures not concentrated on any great subsphere \cite{ChenLiZhu2017,ZhuLpPolytopes2015}. For $p=0$, the problem reduces to the logarithmic Minkowski problem. For nonzero finite even Borel measures, the subspace concentration condition is necessary and sufficient for the existence of an origin-symmetric solution, whereas the case of non-even measures remains open \cite{Bianchi2019,BoroczkyLogBM2012,BoroczkyLogMinkowski2013,ChouWang2006,GuangLiWang2026,JEMS,ZhuLog2014,ZhuCentroAffine2015}.

Similarly, other geometric measures arising from variational formulas can also be extended to their corresponding $L_p$ versions. Among them, the $L_p$ chord measures are directly related to the present paper. For any $p\in\mathbb R$, $q \geq 0$, and a convex body $K$ containing the origin in its interior, the $L_p$ chord measure of $K$ is defined by
$$dF_{p,q}(K,v)=h_K(v)^{1-p}\,dF_q(K,v),\quad \text{for every}\quad v\in S^{n-1}.$$
In particular, if $q=1$, then $F_{p,1}(K,\cdot)=S_{p,n-1}(K,\cdot)$; if $p=1$, then $F_{1,q}(K,\cdot)=F_q(K,\cdot)$ \cite{Lp1}. For $q>0$, Xi, Yang, Zhang, and Zhao solved the $L_p$ chord Minkowski problem when $p>1$ and for even measures when $0<p<1$ \cite[Theorems~1.1 and 1.2]{Lp1}. Subsequently, Guo, Xi, and Zhao removed the evenness assumption for $0 \leq p<1$ \cite[Theorems~1.1--1.3]{Lp2}.

Inspired by the $L_p$ Brunn--Minkowski theory, Xi and Zhao introduced the $L_p$ version of the $q$-th fractional affine area measure \cite[Definition~3.9]{JEMS}. For any $p\in\mathbb R$, $0\neq q>-1$, and a convex body $K$ containing the origin in its interior, its $L_p$ fractional affine area measure $F_{p,q}^{(a)}(K,\cdot)$ is defined by
$$
dF_{p,q}^{(a)}(K,v)=h_K(v)^{1-p}\,dF_q^{(a)}(K,v),\quad \text{for every}\quad v\in S^{n-1}.
$$
If $p=1$, this measure reduces to $F_q^{(a)}(K,\cdot)$, and hence the origin is no longer required to lie in the interior of $K$. If $p<1$, this definition can be extended to convex bodies containing the origin. Moreover, $F_{p,q}^{(a)}(K,\cdot)$ appears in the first variation formula for $\Phi_q$ \cite[Theorem~3.10]{JEMS}. By the definition of $F_{p,q}^{(a)}$ and the homogeneity of $F_q^{(a)}$, the measure $F_{p,q}^{(a)}(K,\cdot)$ is homogeneous of degree $\frac{n(n+q)}q-p$ in $K$. For the $L_p$ fractional affine Minkowski problem, the existence of solutions has been completely characterized for $p=1$ \cite[Theorem~1.2]{JEMS}. For $p=0$, the existence of an origin-symmetric solution has been established if the prescribed measure is even and satisfies the strict subspace concentration condition \cite[Theorem~1.3]{JEMS}.

This paper focuses on the two parameter ranges $0<p<1$ and $p>1$. Our first main result establishes the existence of solutions for even measures when $0<p<1$, while our second main result establishes existence for general measures without assuming evenness when $p>1$.
\begin{theorem}\label{thm:1-1}
	Let $0<p<1$ and $0\neq q>-1$. If $\mu$ is an even finite Borel measure on $S^{n-1}$ that is not concentrated on any great subsphere, then there exists an origin-symmetric convex body $K\in\mathcal K_e^n$ such that
	$$
	F_{p,q}^{(a)}(K,\cdot)=\mu(\cdot).
	$$
\end{theorem}

\begin{theorem}\label{thm:1-2}
	Let $p>1$ and $0\neq q>-1$. If $\mu$ is a finite Borel measure on $S^{n-1}$ that is not concentrated in any closed hemisphere, then there exists a convex body $K\in\mathcal K^n$ with nonnegative support function $h_K\ge0$ such that
	$$
	dF_q^{(a)}(K,\cdot)=h_K^{p-1}\,d\mu,
	\quad \text{when }\quad p\neq\frac{n(n+q)}q,
	$$
	$$
	\frac{dF_q^{(a)}(K,\cdot)}{V(K)}=h_K^{p-1}\,d\mu,
	\quad\text{when } \quad p=\frac{n(n+q)}q.
	$$
	Moreover, $h_K>0$ if $\mu$ is discrete or if $p\ge n$.
\end{theorem}

\section{Preliminaries}

In this section, we collect the notation and results needed in the following sections.

\subsection{Basics of convex bodies}

Throughout this paper, we assume that $n\ge2$. A \textit{convex body} in $\mathbb R^n$ is a compact convex set with nonempty interior. We denote by $\mathcal K^n$ the class of all convex bodies in $\mathbb R^n$, by $\mathcal K_o^n$ the class of convex bodies containing the origin in their interiors, and by $\mathcal K_e^n$ the class of convex bodies that are symmetric about the origin. Let $B$ and $S^{n-1}$ denote the unit ball and unit sphere in $\mathbb R^n$, respectively. For details on the theory of convex bodies, see Schneider \cite{S}.

For any nonempty compact set $K\subset\mathbb R^n$, its \textit{support function} $h_K:\mathbb R^n\to\mathbb R$ is defined by
\begin{equation}\label{eq:2-1}
	h_K(v):=\max\{x\cdot v:x\in K\},\quad\text{for~ all} \quad v\in\mathbb R^n.
\end{equation}
The support function $h_K$ is continuous on $\mathbb R^n$. If $K\in\mathcal K_o^n$, then $h_K$ is strictly positive on $\mathbb R^n\setminus\{o\}$. For any nonempty compact convex sets $K,L\subset\mathbb R^n$, their \textit{Hausdorff distance} is defined by
$$
d_H(K,L):=\max\left\{\sup_{x\in K}\operatorname{dist}(x,L),\ \sup_{y\in L}\operatorname{dist}(y,K)\right\},
$$
where $\operatorname{dist}(x,L):=\inf_{y\in L}|x-y|$. If $K$, $L$ are convex, $d_H(K,L)=\max_{v\in S^{n-1}}|h_K(v)-h_L(v)|$. If a sequence $(K_i)_{i\in\mathbb N}$ of nonempty compact sets satisfies $d_H(K_i,K) \to 0$ as $i \to \infty$, then we say that \textit{$(K_i)_{i\in\mathbb N}$ converges to $K$ in the Hausdorff metric}. Furthermore, when $K$, $K_1$, $K_2,\cdots$ are convex, this convergence is equivalent to the uniform convergence of $h_{K_i}$ to $h_K$ on $S^{n-1}$.

For each $k\in\{0,1,\ldots,n\}$, let $\mathcal H^k$ denote the \textit{$k$-dimensional Hausdorff measure}. Let $K\in\mathcal K^n$ and $z\in\partial K$. If $v\in S^{n-1}$ satisfies $z\cdot v=h_K(v)$, then $v$ is called an \textit{outer unit normal vector} of $K$ at $z$. Let $\sigma_K\subset\partial K$ denote the set of boundary points having more than one outer unit normal vector. Note that $\mathcal H^{n-1}(\sigma_K)=0$. Define the Gauss map of $K$ by
$$
\nu_K:\partial K\setminus\sigma_K\longrightarrow S^{n-1},
$$
where $\nu_K(z)$ is the unique outer unit normal vector of $K$ at $z$. For any Borel set $\omega\subset S^{n-1}$, denote \textit{the preimage of $\omega$ under the Gauss map $\nu_K$} by
\begin{equation}\label{eq:2-2}
	\nu_K^{-1}(\omega):=\{z\in\partial K\setminus\sigma_K:\nu_K(z)\in\omega\}.
\end{equation}
Furthermore, for the above set $\omega$, the surface area measure $S_{n-1}(K,\cdot)$ of $K$ is defined by $S_{n-1}(K,\omega):=\mathcal H^{n-1}\bigl(\nu_K^{-1}(\omega)\bigr)$.

Let $K\in\mathcal K^n$ and $z\in K$. The \textit{radial function} $\rho_{K,z}:S^{n-1}\to[0,\infty)$ of $K$ with respect to $z$ is defined by
\begin{equation}\label{eq:2-3}
	\rho_{K,z}(u):=\max\{t\geq0:z+tu\in K\},\qquad u\in S^{n-1}.
\end{equation}
If $z\in\operatorname{int}K$, then $\rho_{K,z}$ is strictly positive and continuous on $S^{n-1}$. If $z=o$, we write $\rho_K:=\rho_{K,o}$. By the above definition, we have
\begin{equation}\label{eq:2-4}
	\rho_{K+x_0,z+x_0}(u)=\rho_{K,z}(u),\qquad u\in S^{n-1},
\end{equation}
for all $x_0\in\mathbb R^n$. In particular, $\rho_{K-z}=\rho_{K,z}$ when $x_0=-z$. For any $K,K_1,K_2,\ldots\in\mathcal K_o^n$, $(K_i)_{i \in \mathbb N}$ converges to $K$ in the Hausdorff metric if and only if $(\rho_{K_i})_{i \in \mathbb N}$ converges uniformly to $\rho_K$ on $S^{n-1}$. For $K\in\mathcal K^n$ and $z\in\partial K$, set
\begin{equation}\label{eq:2-5}
	\Lambda_{K,z}^+:=\{u\in S^{n-1}:\rho_{K,z}(u)>0\}.
\end{equation}
If $z\in\partial K\setminus\sigma_K$, then, since \(K\) is convex and $\nu_K(z)$ is the unique outer unit normal of $K$ at $z$, we obtain
\begin{equation}\label{eq:2-6}
	\{u\in S^{n-1}:u\cdot\nu_K(z)<0\}\subset\Lambda_{K,z}^+\subset\{u\in S^{n-1}:u\cdot\nu_K(z)\leq0\}.
\end{equation}
For any $K\in\mathcal K_o^n$, we write $\omega_K:=\{u\in S^{n-1}:\rho_K(u)u\in\sigma_K\}$. Then $\mathcal H^{n-1}(\omega_K)=0$. Define the \textit{radial Gauss map} of $K$ by $\alpha_K:S^{n-1}\setminus\omega_K\longrightarrow S^{n-1}$, where $\alpha_K(u):=\nu_K(\rho_K(u)u)$.

Let $\Omega\subset S^{n-1}$ be a closed set that is not contained in any closed hemisphere, and $h:\Omega\to \mathbb R$ be a continuous function. The \textit{Wulff shape} $[h]$ determined by $h$ is defined by
\begin{equation}\label{eq:2-7}
	[h]:=\{x\in\mathbb R^n:x\cdot v\leq h(v)\text{ for all }v\in\Omega\}.
\end{equation}
If \(h\) is nonnegative on \(\Omega\), then $[h]$ is a compact convex set containing the origin. If $h$ is strictly positive on $\Omega$, then the origin is an interior point of $[h]$. If $\Omega=-\Omega$ and $h$ is even, then $[h]$ is origin-symmetric. Whenever \([h]\neq\varnothing\), we have $h_{[h]}(v)\leq h(v)$ for any $v \in \Omega$. In particular, if $K\in\mathcal K_o^n$ and $\Omega=S^{n-1}$, then $[h_K]=K$. For any finite Borel measure $\mu$ on $S^{n-1}$, let $\operatorname{supp}\mu$ denote its \textit{support}. Throughout this paper, a discrete measure means a finite Borel measure with finite support. If $[h]\in\mathcal K^n$, then its surface area measure satisfies $\operatorname{supp}S_{n-1}([h],\cdot)\subset$ $ \Omega$, and $h_{[h]}(v)=h(v)$ for $S_{n-1}([h],\cdot)$-almost every $v\in\Omega$. If $h_i,h:\Omega\to(0,\infty)$ are continuous and $h_i$ converge uniformly to $h$ on $\Omega$, then $[h_i]$ converge to $[h]$ in the Hausdorff metric.

Let $\mathcal P^n$ and $\mathcal P_o^n$ denote the classes of all polytopes in $\mathcal K^n$ and $\mathcal K_o^n$, respectively. Fix distinct vectors $v_1,\ldots,v_N\in S^{n-1}$ that are not contained in any closed hemisphere, and set $\Omega:=\{v_1,\ldots,v_N\}$. Write $\mathbb R_+:=[0,\infty)$. For any $z=(z_1,\ldots,z_N)\in\mathbb R_+^N$, define
\begin{equation}\label{eq:2-8}
	P(z):=[z]=\bigcap_{i=1}^N\{x\in\mathbb R^n:x\cdot v_i\leq z_i\}.
\end{equation}
Furthermore, $P(\lambda z)=\lambda P(z)$ for any $\lambda>0$. If $z^{(k)},z\in\mathbb R_+^N$ and $(z^{(k)})_{k \in \mathbb N}$ converges to $z$, then $(P(z^{(k)}))_{k \in \mathbb N}$ converges to $P(z)$ in the Hausdorff metric. If $z\in\operatorname{int}\mathbb R_+^N$, then $P(z)\in\mathcal P_o^n$.

\subsection{Fractional integral affine surface area and fractional affine area measures}

Throughout this subsection, we assume that $0\neq q>-1$. We review the definitions and properties of the $q$-th fractional integral affine surface area $\Phi_q$, the $q$-th fractional affine area measure $F_q^{(a)}$, and the $L_p$ fractional affine area measure $F_{p,q}^{(a)}$.

Let $K\in\mathcal K^n$, $u\in S^{n-1}$, and $y\in\mathbb R^n$. Define
\begin{equation}\label{eq:2-9}
	X_K(y,u):=\mathcal H^1\bigl(K\cap(y+\mathbb Ru)\bigr)
\end{equation}
to be the \textit{parallel X-ray function} of $K$ in the direction $u$. When $y\in K$, this function can be expressed in terms of the radial function as follows:
\begin{equation}\label{eq:2-10}
	X_K(y,u)=\rho_{K,y}(u)+\rho_{K,y}(-u).
\end{equation}
Let $y|u^\perp$ denote the \textit{orthogonal projection} of $y$ onto $u^\perp$. For any $E\subset\mathbb R^n$, write $E|u^\perp:=\{x|u^\perp:x\in E\}$. Since $y+\mathbb Ru=(y|u^\perp)+\mathbb Ru$, we have
\begin{equation}\label{eq:2-11}
	X_K(y,u)=X_K(y|u^\perp,u)
	\quad\text{and}\quad
	y|u^\perp\in K|u^\perp
	\iff(y+\mathbb Ru)\cap K\neq\emptyset.
\end{equation}
Since $(\operatorname{int}K)|u^\perp = \operatorname{relint} (K|u^\perp)$, if $y|u^\perp \in \operatorname{relint} (K|u^\perp)$, then $X_K(y,u)>0$. Moreover, write
\begin{equation}\label{eq:2-12}
	I_{q+1}(K,u):=\int_{u^\perp}X_K(y,u)^{q+1}\,d\mathcal H^{n-1}(y).
\end{equation}
Since $K\in\mathcal K^n$, $X_K(\cdot,u)$ is bounded, vanishes outside the compact set $K|u^\perp$, and is strictly positive on $\operatorname{relint}(K|u^\perp)$, which has positive $\mathcal H^{n-1}$-measure. Thus, $0< I_{q+1}(K,u)<$ $\infty$ for all $K \in \mathcal K^n$ and $u \in S^{n-1}$. Define the radial function of the \textit{$q$-th normalized radial mean body} $S_qK$ by
\begin{equation}\label{eq:2-13}
	\rho_{S_qK}(u)
	:= I_{q+1}(K,u)^{1/q} =\left(\int_{u^\perp}X_K(y,u)^{q+1}\,d\mathcal H^{n-1}(y)\right)^{1/q}.
\end{equation}
By Fubini's theorem, \eqref{eq:2-13} is equivalent to $S_qK = [(q+1)V(K)]^{1/q}R_qK$, where $R_qK$ denotes the radial $q$-th mean body introduced by Gardner and Zhang \cite{GardnerZhang1998}.
Since $\rho_{S_qK}$ is a strictly positive, continuous, and even function, $S_qK$ is an origin-symmetric star body \cite{JEMS}.

Define the \textit{$q$-th fractional integral affine surface area} $\Phi_q(K)$ of $K$ by
\begin{equation}\label{eq:2-14}
	\Phi_q(K)
	:=V(S_qK)^{q/n}
	=\left[
	\frac1n\int_{S^{n-1}}
	\left(\int_{u^\perp}X_K(y,u)^{q+1}\,d\mathcal H^{n-1}(y)\right)^{n/q}du
	\right]^{q/n}.
\end{equation}
By \eqref{eq:2-9} and \eqref{eq:2-14}, $\Phi_q$ is homogeneous of degree $n+q$ in $K$. Moreover, $\Phi_q$ is translation invariant, $\mathrm{SL}(n)$-invariant, and continuous on $\mathcal K^n$ with respect to the Hausdorff metric \cite{JEMS}. We give the following two-sided comparison estimate between $\Phi_q(K)$ and $V(K)$.
\begin{lemma}[{\cite[Lemma~5.2]{JEMS}}]\label{lem:2-1}
	Let $0\neq q>-1$. There exists a constant $c=c(n,q)>0$ such that
	\begin{equation}\label{eq:2-15}
		\frac1c\le\frac{\Phi_q(K)^{1/(n+q)}}{V(K)^{1/n}}\le c
	\end{equation}
	for every $K\in\mathcal K^n$.
\end{lemma}
\begin{proof}
	Set $\mathcal R(K):=\Phi_q(K)^{1/(n+q)}/V(K)^{1/n}$, and take a minimizing sequence $(K_i)_{i\in\mathbb N}$ for the infimum of $\mathcal R$ over $\mathcal K^n$. Note that $\mathcal R$ is affine invariant in $K$. For each $K_i$, there exists an invertible affine transformation $\mathcal A_i$ such that $B$ is the John ellipsoid of $\widetilde K_i:=\mathcal A_iK_i$ and 
	$$\mathcal R(\widetilde K_i)=\mathcal R(K_i)\to\inf_{K\in\mathcal K^n}\mathcal R(K) \quad \text{as} \quad i \to \infty.$$
	By John's theorem, $B\subset\widetilde K_i\subset nB$.
	
	Since the sequence $(\widetilde K_i)_{i \in \mathbb N}$ is uniformly bounded, by the Blaschke selection theorem, there exists a subsequence $(\widetilde K_{i_j})$ that converges to a compact convex set $Q_1$ in the Hausdorff metric. Since $B \subset \widetilde K_i \subset nB$ for all $i$, $B \subset Q_1 \subset nB$ and $Q_1\in\mathcal K^n$. By the continuity of $\mathcal R$ on $\mathcal K^n$ with respect to the Hausdorff metric, we obtain $\mathcal R(Q_1)=\inf_{K\in\mathcal K^n}\mathcal R(K)$. Similarly, there exists $Q_2\in\mathcal K^n$ satisfying $B \subset Q_2 \subset nB$ and $\mathcal R(Q_2)=\sup_{K\in\mathcal K^n}\mathcal R(K)$. Combining $B \subset Q_1, Q_2 \subset nB$ with \eqref{eq:2-9} and \eqref{eq:2-14}, we obtain $0 < \mathcal R(Q_1)\le\mathcal R(Q_2) < \infty$. Thus, taking
	$$
	c:=\max\left\{\mathcal R(Q_2),\frac1{\mathcal R(Q_1)}\right\},
	$$
	we obtain the desired conclusion.
\end{proof}

For any $K\in\mathcal K^n$ and $z\in\partial K$, if the integral on the right-hand side below is finite, define the \textit{$q$-th dual mixed volume} of $K$ and the star body $S_qK$ with respect to $z$ by
\begin{equation}\label{eq:2-16}
	\widetilde V_q(K,S_qK,z)
	:=\frac1n\int_{\Lambda_{K,z}^{+}}\rho_{K,z}(u)^q\rho_{S_qK}(u)^{n-q}\,du,
\end{equation}
where $\Lambda_{K,z}^{+}$ is defined by \eqref{eq:2-5}. By \cite[Corollary~3.4]{JEMS}, this integral is finite for $\mathcal H^{n-1}$-almost every $z\in\partial K$. Set $\widetilde V_q(K,S_qK,z)=0$ on the remaining set of measure zero. We next give the translation invariance of the dual mixed volume.

\begin{lemma}\label{lem:2-2}
	Let $0\neq q>-1$, $K\in\mathcal K^n$, and $x_0\in\mathbb R^n$. Then
	\begin{equation}\label{eq:2-17}
		\widetilde V_q\bigl(K+x_0,S_q(K+x_0),z+x_0\bigr)
		=\widetilde V_q(K,S_qK,z)
	\end{equation}
	for $\mathcal H^{n-1}$-almost every $z\in\partial K$.
\end{lemma}

\begin{proof}
	By \eqref{eq:2-4} and \eqref{eq:2-5}, for any $z\in\partial K$ and $u\in S^{n-1}$, we have
	\begin{equation}\label{eq:2-18}
		\rho_{K+x_0,z+x_0}(u)=\rho_{K,z}(u)
		\quad\text{and}\quad
		\Lambda_{K+x_0,z+x_0}^{+}=\Lambda_{K,z}^{+}.
	\end{equation}
	Next, we show that $S_q(K+x_0)=S_qK$. For any $u\in S^{n-1}$, write $x_0|u^\perp:=x_0-(x_0\cdot u)u\in u^\perp$. Then $(y+\mathbb Ru)-x_0=y-x_0|u^\perp+\mathbb Ru$ for every $y \in u^{\perp}$. Thus, by \eqref{eq:2-9} and the translation invariance of $\mathcal H^1$, we obtain $X_{K+x_0}(y,u)=X_K(y-x_0|u^\perp,u)$.
	Furthermore, making the change of variables $w=y-x_0|u^\perp$ in $u^\perp$, we obtain
	\begin{equation}\label{eq:2-19}
		\begin{aligned}
			\rho_{S_q(K+x_0)}(u)
			&=\left(\int_{u^\perp}X_K(y-x_0|u^\perp,u)^{q+1}\,d\mathcal H^{n-1}(y)\right)^{1/q}\\
			&=\left(\int_{u^\perp}X_K(w,u)^{q+1}\,d\mathcal H^{n-1}(w)\right)^{1/q} =\rho_{S_qK}(u).
		\end{aligned}
	\end{equation}
	By the arbitrariness of $u$, we obtain $S_q(K+x_0)=S_qK$. Combining this with \eqref{eq:2-16} and \eqref{eq:2-18}, we obtain the desired conclusion.
\end{proof}

Following \cite[Definition~3.1]{JEMS}, define the \textit{$q$-th fractional affine area measure} $F_q^{(a)}(K,\cdot)$ of the convex body $K$ by
\begin{equation}\label{eq:2-20}
	F_q^{(a)}(K,\omega)
	:=(q+1)\int_{\nu_K^{-1}(\omega)}\widetilde V_q(K,S_qK,z)\,d\mathcal H^{n-1}(z),
\end{equation}
where $\omega\subset S^{n-1}$ is a Borel set. By \cite[Corollary~3.5]{JEMS}, $F_q^{(a)}(K,\cdot)$ is a finite Borel measure. By \eqref{eq:2-20} and the definition of the surface area measure, $F_q^{(a)}(K,\cdot)$ is absolutely continuous with respect to $S_{n-1}(K,\cdot)$. Hence, if $[h]\in\mathcal K^n$, where $[h]$ is the Wulff shape defined by \eqref{eq:2-7}, then $\operatorname{supp}F_q^{(a)}([h],\cdot)\subset\Omega$, and
\begin{equation}\label{eq:2-21}
	h_{[h]}(v)=h(v)
	\quad\text{for }F_q^{(a)}([h],\cdot)\text{-almost every }v\in\Omega.
\end{equation}
By \eqref{eq:2-21}, for any $P=P(z)\in\mathcal P_o^n$ defined in \eqref{eq:2-8}, we obtain
\begin{equation}\label{eq:2-22}
	F_q^{(a)}(P,\{v_i\})>0\implies h_P(v_i)=z_i
\end{equation}
for each $i=1,\ldots,N$. Moreover, $F_q^{(a)}(K,\cdot)$ is homogeneous in $K$ of degree $\frac{n(n+q)}q-1$ and is translation invariant \cite[Section~3]{JEMS}. By \eqref{eq:2-16}, \eqref{eq:2-20}, and the origin symmetry of $S_qK$, we obtain that $F_q^{(a)}(K,\cdot)$ is even if $K\in\mathcal K_e^n$. By \cite[Theorem~3.11]{JEMS}, we obtain

\begin{equation}\label{eq:2-23}
	\int_{S^{n-1}}h_K(v)\,dF_q^{(a)}(K,v)
	=\frac{n+q}{2}\Phi_q(K)^{n/q}.
\end{equation}

Following \cite[Definition~3.9]{JEMS}, for $p\in\mathbb R$ and $K\in\mathcal K_o^n$, define the \textit{$L_p$ fractional affine area measure} $F_{p,q}^{(a)}(K,\cdot)$ by
\begin{equation}\label{eq:2-24}
	dF_{p,q}^{(a)}(K,v)=h_K(v)^{1-p}\,dF_q^{(a)}(K,v).
\end{equation}
If $p=1$, this measure reduces to $F_q^{(a)}(K,\cdot)$, which is defined for all $K\in\mathcal K^n$. If $p<1$, this definition also extends to convex bodies containing the origin. $F_{p,q}^{(a)}(K,\cdot)$ is homogeneous in $K$ of degree $\frac{n(n+q)}q-p$. Moreover, $F_{p,q}^{(a)}(K,\cdot)$ appears in the first variation formula for $\Phi_q$ along $L_p$ Minkowski combinations (see \cite[Theorem~3.10]{JEMS}).

\subsection{\texorpdfstring{Weak continuity of $L_p$ fractional affine area measures}{Weak continuity of Lp fractional affine area measures}}

In this subsection, we prove the weak continuity of the fractional affine area measure $F_q^{(a)}(K,\cdot)$ in $K$ and give the corresponding conclusion for its $L_p$ version $F_{p,q}^{(a)}(K,\cdot)$. First, we give another integral representation of the dual mixed volume and the fractional affine area measure.

\begin{lemma}\label{lem:2-3}
	Let $0\neq q>-1$ and $K\in\mathcal K^n$. Then, for $\mathcal H^{n-1}$-almost every $z\in\partial K$, we obtain
	\begin{equation}\label{eq:2-25}
		\widetilde V_q(K,S_qK,z)
		=\frac1{2n}\int_{S^{n-1}}\rho_{S_qK}(u)^{n-q}X_K(z,u)^q\,du
	\end{equation}
	
\end{lemma}

\begin{proof}
	Take $z\in\partial K\setminus\sigma_K$ such that the integral on the right-hand side of \eqref{eq:2-16} is finite. Set $v:=\nu_K(z)$ and $A:=\Lambda_{K,z}^{+}$, where $\Lambda_{K,z}^{+}$ is defined by \eqref{eq:2-5}. Note that the sphere $S^{n-1}$ can be decomposed into the union of the following four pairwise disjoint sets:
	$$
	S^{n-1}
	=[A\setminus(A\cap(-A))]
	\cup[(-A)\setminus(A\cap(-A))]
	\cup(A\cap(-A))\cup[S^{n-1}\setminus(A\cup(-A))].
	$$
	By \eqref{eq:2-6}, we have $A\cap(-A)\subset v^\perp\cap S^{n-1}$ and $S^{n-1}\setminus(A\cup(-A))\subset v^\perp\cap S^{n-1}$. Thus, both sets have spherical measure zero. Note that $ \{u\in S^{n-1}:X_K(z,u)=0\} = S^{n-1}\setminus(A\cup(-A))$. Even if $-1<q<0$, $X_K(z,u)^q$ may be undefined only on a set of spherical measure zero. Hence, we may define the integrand arbitrarily on this set without changing the value of the integral. Combining \eqref{eq:2-10}, the origin symmetry of $S_qK$, and the change of variables $u\mapsto-u$, we obtain
	$$
	\int_{S^{n-1}}\rho_{S_qK}(u)^{n-q}X_K(z,u)^q\,du
	=2\int_{\Lambda_{K,z}^{+}}\rho_{K,z}(u)^q\rho_{S_qK}(u)^{n-q}\,du.
	$$
	Since $\mathcal H^{n-1}(\sigma_K)=0$ and the integral on the right-hand side of \eqref{eq:2-16} is finite for $\mathcal H^{n-1}$-almost every $z\in\partial K$, \eqref{eq:2-25} follows from \eqref{eq:2-16}.
\end{proof}
By \eqref{eq:2-20} and the above lemma, the fractional affine area measure $F_q^{(a)}(K,\cdot)$ can be expressed as
\begin{equation}\label{eq:2-26}
	F_q^{(a)}(K,\omega)
	=\frac{q+1}{2n}\int_{\nu_K^{-1}(\omega)}
	\left(\int_{S^{n-1}}\rho_{S_qK}(u)^{n-q}X_K(z,u)^q\,du\right)
	\,d\mathcal H^{n-1}(z),
\end{equation}
where $\omega$ is a Borel set in $S^{n-1}$. Furthermore, for $K\in\mathcal K_o^n$ and $g\in C(S^{n-1})$, by \eqref{eq:2-26}, the finiteness of $F_q^{(a)}(K,\cdot)$, Fubini's theorem, and the area formula for the radial parametrization of $\partial K$, we obtain
\begin{equation}\label{eq:2-27}
	\begin{aligned}
		\int_{S^{n-1}}g(v)\,dF_q^{(a)}(K,v)
		&=\frac{q+1}{2n}
		\int_{S^{n-1}}\int_{\partial K}
		\rho_{S_qK}(u)^{n-q}X_K(z,u)^qg(\nu_K(z))
		\,d\mathcal H^{n-1}(z)\,du\\
		&=\frac{q+1}{2n}
		\int_{S^{n-1}}\int_{S^{n-1}}
		\rho_{S_qK}(u)^{n-q}X_K(\rho_K(w)w,u)^q\\
		&\qquad \qquad \qquad \qquad \quad \times \rho_K(w)^n {h_K(\alpha_K(w))}^{-1}
		g(\alpha_K(w))\,dw\,du.
	\end{aligned}
\end{equation}
Here, $\alpha_K$ denotes the radial Gauss map defined in Section~2.1. In the integral over $S^{n-1}$, we may extend it arbitrarily to the measure-zero set $\omega_K$ without changing the value of the integral.

By \eqref{eq:2-27}, to prove the weak continuity of the fractional affine area measure, it suffices to show that the integrals against continuous test functions converge. Thus, we need the following generalized dominated convergence theorem. Let $f_k,\varphi_k,f,\varphi$ be integrable functions on a measure space. Assume that $f_k\to f$, $\varphi_k\to\varphi$, and $|f_k|\le\varphi_k$ hold almost everywhere. If $\int\varphi_k\to\int\varphi$, then $\int f_k\to\int f$. The classical theorem corresponds to the special case of a constant dominating sequence $\varphi_k \equiv \varphi$.

To apply the above theorem, we first establish two preliminary results needed to prove the almost everywhere convergence of the integrand in \eqref{eq:2-27}. These results concern the properties of the radial Gauss map and the X-ray function under Hausdorff convergence, respectively.
\begin{lemma}[{\cite[Lemma~2.2]{L23}}]\label{lem:2-4}
	Let $K_i,K\in\mathcal K_o^n$ with $K_i\to K$ in the Hausdorff metric. Then, 
	\begin{equation}\label{eq:2-28}
		\alpha_{K_i}(w)\longrightarrow\alpha_K(w) \quad \text{as }i\to\infty,
	\end{equation}
	for $\mathcal H^{n-1}$-almost every $w\in S^{n-1}$.
\end{lemma}
\begin{lemma}\label{lem:2-5}
	Let $K_i,K\in\mathcal K^n$ with $K_i\to K$ in the Hausdorff metric. For any $u\in S^{n-1}$, write $D_i:=K_i|u^\perp$ and $D:=K|u^\perp$. If $y_i,y\in u^\perp$, $y_i\to y$, and $y\notin\operatorname{relbd}D$, then
	\begin{equation}\label{eq:2-29}
		X_{K_i}(y_i,u)\longrightarrow X_K(y,u).
	\end{equation}
	In particular, for every $y\in u^\perp\setminus\operatorname{relbd}D$, we have $X_{K_i}(y,u)\to X_K(y,u)$.
\end{lemma}
\begin{proof}
	Since the orthogonal projection is a $1$-Lipschitz map, $K_i\to K$ implies that $D_i\to D$ in the Hausdorff metric. Next, we consider the following cases according to the position of $y$.
	
	If $y\notin D$, then \eqref{eq:2-11} yields $X_K(y,u)=0$. Note that
	$$
	\begin{aligned}
		|\operatorname{dist}(y_i,D_i)-\operatorname{dist}(y,D)|
		&\le |\operatorname{dist}(y_i,D_i)-\operatorname{dist}(y_i,D)|
		+|\operatorname{dist}(y_i,D)-\operatorname{dist}(y,D)|\\
		&\le d_H(D_i,D)+|y_i-y|.
	\end{aligned}
	$$
	Since $y_i\to y$, $D_i\to D$, and $D$ is closed, we have $\operatorname{dist}(y_i,D_i)\to\operatorname{dist}(y,D)>0$. Thus, $y_i\notin D_i$ for all sufficiently large $i$. By \eqref{eq:2-11}, we have $X_{K_i}(y_i,u)=0$ for such $i$. This proves \eqref{eq:2-29} in the case $y\notin D$.
	
	If $y\in\operatorname{relint}D$, then $\operatorname{relint}(K|u^\perp)=(\operatorname{int}K)|u^\perp$ yields a number $t_0\in\mathbb R$ such that $z:=y+t_0u\in\operatorname{int}K$. Set $z_i:=y_i+t_0u$. Since $z_i\to z$, $z\in\operatorname{int}K$, and $K_i\to K$, we have $z_i\in $ $ \operatorname{int}K_i$ for all sufficiently large $i$. Note that
	$$
	d_H(K_i-z_i,K-z)\le d_H(K_i,K)+|z_i-z|\longrightarrow0.
	$$
	Thus, $(K_i-z_i)_{i\in\mathbb N}$ converges to $K-z$ in the Hausdorff metric. Since $K_i-z_i,K-z\in\mathcal K_o^n$ for all sufficiently large $i$, $\rho_{K_i-z_i}$ converge uniformly to $\rho_{K-z}$ on $S^{n-1}$. Hence, by \eqref{eq:2-4}, \eqref{eq:2-10}, \eqref{eq:2-11}, $z_i|u^\perp=y_i$, and $z|u^\perp=y$, we obtain
	$$
	\begin{aligned}
		X_{K_i}(y_i,u)
		=\rho_{K_i-z_i}(u)+\rho_{K_i-z_i}(-u)
		\longrightarrow\rho_{K-z}(u)+\rho_{K-z}(-u)
		=X_K(y,u).
	\end{aligned}
	$$
	This proves \eqref{eq:2-29} in the case $y\in\operatorname{relint}D$.
\end{proof}

\begin{corollary}\label{cor:2-6}
	Let $0\neq q>-1$, $K_i,K\in\mathcal K_o^n$ with $K_i\to K$ in the Hausdorff metric. Then, for $\mathcal H^{n-1}\times\mathcal H^{n-1}$-almost every $(w,u)\in S^{n-1}\times S^{n-1}$,
	\begin{equation}\label{eq:2-30}
		X_{K_i}\bigl(\rho_{K_i}(w)w,u\bigr)^q
		\longrightarrow X_K\bigl(\rho_K(w)w,u\bigr)^q
	\end{equation}
	Moreover, for each $u\in S^{n-1}$,
	\begin{equation}\label{eq:2-31}
		\rho_{S_qK_i}(u)^{n-q}\longrightarrow\rho_{S_qK}(u)^{n-q}.
	\end{equation}
\end{corollary}

\begin{proof}
	For any $w,u\in S^{n-1}$, write $y_i(w,u):=(\rho_{K_i}(w)w)|u^\perp$ and $y(w,u):=(\rho_K(w)w)|u^\perp$. Since $K_i,K\in\mathcal K_o^n$ and the orthogonal projection is $1$-Lipschitz, $K_i\to K$ implies that $\rho_{K_i}$ converge uniformly to $\rho_K$ on $S^{n-1}$ and $y_i(w,u)\to y(w,u)$ for every $(w,u)\in S^{n-1}\times S^{n-1}$.
	
	Next, we claim that for any $w\in S^{n-1}\setminus\omega_K$, if $u\notin\alpha_K(w)^\perp\cap S^{n-1}$, then $y(w,u)\notin $ $ \operatorname{relbd}(K|u^\perp)$, where $\omega_K$ and the radial Gauss map $\alpha_K$ are defined in Section~2.1. Indeed, if $y(w,u)\in\operatorname{relbd}(K|u^\perp)$, then there exists $v'\in S^{n-1}\cap u^\perp$ such that
	$$
	\rho_K(w)w\cdot v'=y(w,u)\cdot v'=h_{K|u^\perp}(v')=h_K(v').
	$$
	Here, the first equality follows from $(\rho_K(w)w)|u^\perp=y(w,u)$ and $v'\in u^\perp$. Thus, since $\alpha_K(w)$ is the unique outer unit normal vector of $K$ at $\rho_K(w)w$, we obtain $\alpha_K(w)=v'\in u^\perp$. The claim follows by contraposition. Note that $\omega_K$ and $\alpha_K(w)^\perp $ $ \cap S^{n-1}$, for fixed $w$, are both sets of measure zero. By Tonelli's theorem, for $\mathcal H^{n-1}\times\mathcal H^{n-1}$-almost every $(w,u)\in S^{n-1}\times S^{n-1}$, we have $y(w,u)\in\operatorname{relint}(K|u^\perp)$ and $X_K(\rho_K(w)w,u)>0$. Hence, by \eqref{eq:2-11} and Lemma~\ref{lem:2-5}, \eqref{eq:2-30} follows from the continuity of the function $t\mapsto t^q$ on $(0,\infty)$.
	
	Fix $u\in S^{n-1}$. Since $\mathcal H^{n-1}(\operatorname{relbd}(K|u^\perp))=0$ and $q+1>0$, Lemma~\ref{lem:2-5} yields
	$$
	X_{K_i}(y,u)^{q+1}\longrightarrow X_K(y,u)^{q+1}
	$$
	for $\mathcal H^{n-1}$-almost every $y\in u^\perp$. Moreover, since $K_i\to K$, there exists $R>0$ such that $K_i,K\subset RB$ for all $i$. Thus,
	$$
	0\le X_{K_i}(y,u)^{q+1}
	\le(2R)^{q+1}\mathbf1_{RB\cap u^\perp}(y),
	$$
	where $\mathbf 1_{RB\cap u^\perp}$ denotes the indicator function of $RB\cap u^\perp$. Hence, the dominated convergence theorem yields
	$$
	\int_{u^\perp}X_{K_i}(y,u)^{q+1}\,d\mathcal H^{n-1}(y)
	\longrightarrow\int_{u^\perp}X_K(y,u)^{q+1}\,d\mathcal H^{n-1}(y)>0.
	$$
	Here, the strict positivity follows from $\mathcal H^{n-1}(\operatorname{relint}(K|u^\perp))>0$ and $X_K(y,u)>0$ for all $y\in\operatorname{relint}(K|u^\perp)$. Finally, \eqref{eq:2-31} follows from \eqref{eq:2-13} and the continuity of $t\mapsto t^{(n-q)/q}$ on $(0,\infty)$.
\end{proof}

With the above preliminary results, we now use the generalized dominated convergence theorem to prove the weak continuity of the fractional affine area measure.

\begin{theorem}\label{thm:2-7}
	Let $0\neq q>-1$ and $K_i,K\in\mathcal K^n$. If $(K_i)_{i \in \mathbb N}$ converges to $K$ in the Hausdorff metric, then
	$$
	F_q^{(a)}(K_i,\cdot)\rightharpoonup F_q^{(a)}(K,\cdot).
	$$
	
\end{theorem}

\begin{proof}
	Take $x_0\in\operatorname{int}K$. Since $K_i\to K$, we have $x_0\in\operatorname{int}K_i$ for all sufficiently large $i$. By the translation invariance of $F_q^{(a)}$, after discarding finitely many terms, we may assume without loss of generality that $K_i,K\in\mathcal K_o^n$.
	
	Fix $g\in C(S^{n-1})$. By \eqref{eq:2-27}, we have
	
	$$
	\int_{S^{n-1}}g(v)\,dF_q^{(a)}(K_i,v)
	=\frac{q+1}{2n}\int_{S^{n-1}}\int_{S^{n-1}}f_i(w,u)\,dw\,du,
	$$
	where
	$$
	\begin{aligned}
		f_i(w,u):={}&\rho_{S_qK_i}(u)^{n-q}
		X_{K_i}\bigl(\rho_{K_i}(w)w,u\bigr)^q h_{K_i}\bigl(\alpha_{K_i}(w)\bigr)^{-1}
		\rho_{K_i}(w)^n g\bigl(\alpha_{K_i}(w)\bigr).
	\end{aligned}
	$$
	Define $f$ similarly by replacing $K_i$ with $K$. Since $K_i,K\in\mathcal K_o^n$, $K_i\to K$ implies that $(h_{K_i})_{i\in\mathbb N}$ and $(\rho_{K_i})_{i\in\mathbb N}$ converge uniformly to $h_K$ and $\rho_K$ on $S^{n-1}$, respectively. Note that $h_K>0$ on $S^{n-1}$. By Lemma~\ref{lem:2-4} and the continuity of both $h_K$ and $g$, we obtain
	$$
	h_{K_i}\bigl(\alpha_{K_i}(w)\bigr)^{-1}
	\longrightarrow h_K\bigl(\alpha_K(w)\bigr)^{-1} \quad \text{and} \quad g\bigl(\alpha_{K_i}(w)\bigr)
	\longrightarrow g\bigl(\alpha_K(w)\bigr)
	$$
	for $\mathcal H^{n-1}$-almost every $w\in S^{n-1}$. Combining these with Corollary~\ref{cor:2-6}, we obtain
	\begin{equation}\label{eq:2-32}
		f_i(w,u)\longrightarrow f(w,u)
	\end{equation}
	for $\mathcal H^{n-1}\times\mathcal H^{n-1}$-almost every $(w,u)\in S^{n-1}\times S^{n-1}$.
	
	On the other hand, since $g$ is continuous on the compact set $S^{n-1}$, there exists $M>0$ such that $|g(v)|\le M$ for every $v\in S^{n-1}$. Moreover, since $K_i\to K$ and $K_i,K\in\mathcal K_o^n$, there exists $r>0$ such that $rB\subset K_i\cap K$ for all $i\in\mathbb N$. Thus, setting $c:=M/r$, we have $|g(v)|/h_{K_i}(v)\le c$ for every $v\in S^{n-1}$ and $i\in\mathbb N$. For any $(w,u)\in S^{n-1}\times S^{n-1}$, set
	$$
	\varphi_i(w,u):=c\,\rho_{S_qK_i}(u)^{n-q}
	X_{K_i}\bigl(\rho_{K_i}(w)w,u\bigr)^q\rho_{K_i}(w)^n,
	$$
	and define $\varphi$ similarly by replacing $K_i$ with $K$. Then
	\begin{equation}\label{eq:2-33}
		|f_i(w,u)|\le\varphi_i(w,u),\qquad
		|f(w,u)|\le\varphi(w,u).
	\end{equation}
	By Corollary~\ref{cor:2-6} and the uniform convergence of $\rho_{K_i}$ to $\rho_K$, we obtain
	\begin{equation}\label{eq:2-34}
		\varphi_i(w,u)\longrightarrow\varphi(w,u)
	\end{equation}
	for $\mathcal H^{n-1}\times\mathcal H^{n-1}$-almost every $(w,u)\in S^{n-1}\times S^{n-1}$. By Lemma~\ref{lem:2-1}, we have $\Phi_q(K)>0$. Combining this with the Hausdorff continuity of $\Phi_q$, \eqref{eq:2-23}, and \eqref{eq:2-27}, we obtain
	\begin{equation}\label{eq:2-35}
		\begin{aligned}
			\int_{S^{n-1}}\int_{S^{n-1}}\varphi_i(w,u)\,dw\,du
			&=\frac{cn(n+q)}{q+1}\Phi_q(K_i)^{n/q}\\
			&\longrightarrow\frac{cn(n+q)}{q+1}\Phi_q(K)^{n/q}
			=\int_{S^{n-1}}\int_{S^{n-1}}\varphi(w,u)\,dw\,du.
		\end{aligned}
	\end{equation}
	Hence, by \eqref{eq:2-32}, \eqref{eq:2-33}, \eqref{eq:2-34}, and \eqref{eq:2-35}, the generalized dominated convergence theorem yields
	$$
	\lim_{i\to\infty}\int_{S^{n-1}}\int_{S^{n-1}}f_i(w,u)\,dw\,du
	=\int_{S^{n-1}}\int_{S^{n-1}}f(w,u)\,dw\,du.
	$$
\end{proof}
Furthermore, the weak continuity of the $L_p$ fractional affine area measure follows from Theorem~\ref{thm:2-7}.
\begin{corollary}\label{cor:2-8}
	Let $0\neq q>-1$ and $K_i,K\in\mathcal K^n$ with $K_i\to K$ in the Hausdorff metric.
	
	(1) If $p<1$ and $o\in K_i\cap K$ for all $i\in\mathbb N$, then $F_{p,q}^{(a)}(K_i,\cdot)\rightharpoonup F_{p,q}^{(a)}(K,\cdot)$.
	
	(2) If $p>1$ and $o\in\operatorname{int}K_i\cap\operatorname{int}K$ for all $i\in\mathbb N$, then $F_{p,q}^{(a)}(K_i,\cdot)\rightharpoonup F_{p,q}^{(a)}(K,\cdot)$.
	
\end{corollary}

\begin{proof}
	Since $K_i,K\in\mathcal K^n$ and $K_i\to K$, $(h_{K_i})_{i\in \mathbb N}$ converges uniformly to $h_K$ on $S^{n-1}$, and there exists a constant $M>0$ such that $h_{K_i}$, $h_K\le M$. If $p<1$ and $o\in K_i\cap K$, then $0\le h_{K_i},h_K\le M$. If $p>1$, since $o\in\operatorname{int}K_i\cap\operatorname{int}K$, there exists a constant $r>0$ such that $r\le h_{K_i},h_K\le M$. In both cases, note that the function $t\mapsto t^{1-p}$ is uniformly continuous on the compact intervals $[0,M]$ and $[r,M]$, respectively. Thus, $(h_{K_i}^{1-p})_{i\in \mathbb N}$ converges uniformly to $h_K^{1-p}$ on $S^{n-1}$.
	
	Set $\mu_i:=F_q^{(a)}(K_i,\cdot)$ and $\mu:=F_q^{(a)}(K,\cdot)$. By Theorem~\ref{thm:2-7}, $K_i\to K$ implies that $\mu_i\rightharpoonup\mu$. Furthermore, since $\mu_i(S^{n-1})\to\mu(S^{n-1})$, $(\mu_i(S^{n-1}))_{i\in\mathbb N}$ is uniformly bounded. Thus, for any $g\in C(S^{n-1})$, combining the boundedness of $g$ on $S^{n-1}$ with the uniform convergence of $h_{K_i}^{1-p}$ to $h_K^{1-p}$, we obtain
	$$
	\begin{aligned}
		\left|\int_{S^{n-1}}g h_{K_i}^{1-p}\,d\mu_i
		-\int_{S^{n-1}}g h_K^{1-p}\,d\mu\right|
		&\le\max_{v\in S^{n-1}}|g(v)|
		\max_{v\in S^{n-1}}|h_{K_i}^{1-p}(v)-h_K^{1-p}(v)|
		\mu_i(S^{n-1})\\
		&\quad+\left|\int_{S^{n-1}}g h_K^{1-p}\,d\mu_i
		-\int_{S^{n-1}}g h_K^{1-p}\,d\mu\right|\\
		&\longrightarrow0.
	\end{aligned}
	$$
	Here, the convergence of the last term to zero follows from $g h_K^{1-p}\in C(S^{n-1})$ and $\mu_i\rightharpoonup\mu$. By \eqref{eq:2-24}, we obtain the desired weak convergence.
\end{proof}

\section{Variational problems for fractional affine area measures}

\subsection{Variation formulas}

For every $\Omega\subset S^{n-1}$, we write $C(\Omega)$ for the space of continuous functions on $\Omega$, and $C^+(\Omega)$ for its subset of strictly positive functions. If $\Omega=-\Omega$, we write $C_e(\Omega)$ for the subspace of even functions in $C(\Omega)$ and $C_e^+(\Omega)$ for the set of strictly positive even continuous functions on $\Omega$.

The following variational formula was established in \cite[Theorem~1.1]{JEMS}.

\begin{theorem}[{\cite[Theorem~1.1]{JEMS}}]\label{thm:3-1}
Let $0\neq q>-1$, $\Omega\subset S^{n-1}$ be a compact set not contained in any closed hemisphere, and $h_0,g\in C(\Omega)$. Suppose that there exists $\delta>0$ such that, for every $|t|<\delta$, the Wulff shape $[h_t]$ is a convex body in $\mathbb R^n$, where
$$
h_t:=h_0+tg+o(t,\,\cdot\,) \quad \text{on } \quad \Omega,
$$
and $o(t,\,\cdot\,)/t$ converges uniformly to 0 on $\Omega$ as $t\rightarrow0$. Then,
\begin{equation}\label{eq:3-1}
\left.\frac{d}{dt}\right|_{t=0}\Phi_q([h_t])
=2\Phi_q([h_0])^{\frac{q-n}{q}}
\int_\Omega g(v)\,dF_q^{(a)}([h_0],v).
\end{equation}
\end{theorem}

Taking $\Omega$ to be a finite set, we obtain the following discrete form of the variational formula.

\begin{corollary}\label{cor:3-2}
Let $0\neq q>-1$, $p\neq0$, $z = (z_1, \ldots, z_N) \in \operatorname{int} \mathbb R_+^N$, and $\beta =(\beta_1, \ldots, \beta_N) \in \mathbb R^N$. Suppose that $v_1,\ldots,v_N\in S^{n-1}$ are distinct and not contained in any closed hemisphere. For all sufficiently small $|t|$, define $z(t)=(z_1(t),\ldots,z_N(t))$, where ${z_i(t)}^{p} := z_i^p + t\beta_i > 0$ for all $i=1, \ldots, N$, and set
$$
P_t:=[z(t)]
=\bigcap_{i=1}^N
\left\{
x\in\mathbb R^n:
x\cdot v_i\le z_i(t)
=(z_i^p+t\beta_i)^{1/p}
\right\}.
$$
Then
\begin{equation}\label{eq:3-2}
\left.\frac{d}{dt}\right|_{t=0}\Phi_q(P_t)
=
\frac{2}{p}\Phi_q(P_0)^{\frac{q-n}{q}}
\sum_{i=1}^N
\beta_iF_{p,q}^{(a)}(P_0,\{v_i\}).
\end{equation}
\end{corollary}
\begin{proof}
Take $\Omega=\{v_1,\ldots,v_N\}$. For all sufficiently small $|t|$, define $h_t,g\in C(\Omega)$ by
$$
h_t(v_i):=z_i(t),\qquad
g(v_i):=\frac{1}{p}z_i^{1-p}\beta_i,
\quad i=1,\ldots,N.
$$
Since $z(t)\in\operatorname{int}\mathbb R_+^N$ and $v_1,\ldots,v_N$ are not contained in any closed hemisphere, we have $P_t=[h_t] \in\mathcal P_o^n$. Moreover, for all $i=1,\ldots,N$, expanding $h_t(v_i)$ at $t=0$ by Taylor's formula, we obtain
$$
h_t(v_i)
=z_i+\frac{t}{p}z_i^{1-p}\beta_i+o(t)
=h_0(v_i)+tg(v_i)+o(t,v_i),
$$
where $o(t,v_i)/t\to0$ as $t\to0$. This implies that $h_t=h_0+tg+o(t,\cdot)$ on $\Omega$. Here, since $\Omega$ is finite, $o(t,\cdot)/t$ converges uniformly to $0$ on $\Omega$.

Theorem~\ref{thm:3-1} yields
\begin{equation}\label{eq:3-3}
\left.\frac{d}{dt}\right|_{t=0}\Phi_q(P_t)
=\frac{2}{p}\Phi_q(P_0)^{\frac{q-n}{q}}
\sum_{i=1}^N z_i^{1-p}\beta_i
F_q^{(a)}(P_0,\{v_i\}).
\end{equation}
By \eqref{eq:2-22} and (2.24), for each $i=1,\ldots,N$, we obtain
\begin{equation}\label{eq:3-4}
\begin{aligned}
z_i^{1-p}F_q^{(a)}(P_0,\{v_i\})
=h_{P_0}(v_i)^{1-p}F_q^{(a)}(P_0,\{v_i\})
=F_{p,q}^{(a)}(P_0,\{v_i\}).
\end{aligned}
\end{equation}
Here, the first equality clearly holds when $F_q^{(a)}(P_0,\{v_i\})=0$. Hence, we obtain \eqref{eq:3-2} by substituting \eqref{eq:3-4} into \eqref{eq:3-3}.
\end{proof}

\subsection{Minimization problems}

In this subsection, we reduce the existence of solutions to the $L_p$ fractional affine Minkowski problem to solving the corresponding minimization problem.

Let $p\neq0$, $0\neq q>-1$, and $\Omega\subset S^{n-1}$ be a compact set that is not contained in any closed hemisphere. For every finite Borel measure $\mu$ on $S^{n-1}$ satisfying $\mu(\Omega)>0$, define the functional $\Psi_{p,q}:C^+(\Omega)\to\mathbb R$ by
\begin{equation}\label{eq:3-5}
\Psi_{p,q}(h)
:=\frac1p\log\int_\Omega h(v)^p\,d\mu(v)
-\frac1{n+q}\log\Phi_q([h]).
\end{equation}
\begin{theorem}\label{thm:3-3}
Let $p>1$, $0\neq q>-1$ and $\mu$ be a finite Borel measure on $S^{n-1}$ that is not concentrated in any closed hemisphere. Suppose $\Omega\subset S^{n-1}$ is a compact set such that $\operatorname{supp}\mu\subset\Omega$. If the minimization problem
\begin{equation}\label{eq:3-6}
\inf\left\{\Psi_{p,q}(h):h\in C^+(\Omega)\right\}
\end{equation}
has a solution $h_0\in C^+(\Omega)$, then there exists $K_0\in\mathcal K_o^n$ such that the following measure identities hold on $S^{n-1}$:
$$
F_{p,q}^{(a)}(K_0,\cdot)=\mu,
\qquad\text{when }~p\neq\frac{n(n+q)}q,
$$
$$
\frac{F_{p,q}^{(a)}(K_0,\cdot)}{V(K_0)}=\mu,
\qquad\text{when }~p=\frac{n(n+q)}q.
$$
\end{theorem}

\begin{proof}
For any $g\in C(\Omega)$, set $h_t:=h_0+tg$. Since $h_0>0$ on the compact set $\Omega$, we obtain $h_t\in C^+(\Omega)$ for sufficiently small $|t|$. By the minimality of $h_0$ and Theorem~\ref{thm:3-1}, we have
$$
\begin{aligned}
0
&=\left.\frac{d}{dt}\right|_{t=0}\Psi_{p,q}(h_t)
=\frac{\int_\Omega h_0(v)^{p-1}g(v)\,d\mu(v)}
{\int_\Omega h_0(v)^p\,d\mu(v)}
-\frac{2\int_\Omega g(v)\,dF_q^{(a)}([h_0],v)}{(n+q)\Phi_q([h_0])^{n/q}}.
\end{aligned}
$$
Thus, the arbitrariness of $g\in C(\Omega)$ yields
\begin{equation}\label{eq:3-7}
dF_q^{(a)}([h_0],\cdot)
=\frac{(n+q)\Phi_q([h_0])^{n/q}}
{2\int_\Omega h_0(v)^p\,d\mu(v)}
h_0^{p-1}\,d\mu
\quad\text{on }\Omega.
\end{equation}
By \eqref{eq:2-21}, (2.24), and the fact that $h_0>0$ on $\Omega$, we get
$$
F_{p,q}^{(a)}([h_0],\cdot)
=\frac{(n+q)\Phi_q([h_0])^{n/q}}
{2\int_\Omega h_0(v)^p\,d\mu(v)}
\mu
\quad\text{on }\Omega.
$$
Note that the measure $F_{p,q}^{(a)}(K,\cdot)$ is homogeneous of degree $\frac{n(n+q)}q-p$ in $K$. We may  therefore rescale $[h_0]$ to obtain $K_0\in\mathcal K_o^n$ such that
$$
F_{p,q}^{(a)}(K_0,\cdot)=\mu
\quad\text{on }\Omega
$$
when $p\neq\frac{n(n+q)}q$, and
$$
\frac{F_{p,q}^{(a)}(K_0,\cdot)}{V(K_0)}=\mu
\quad\text{on }\Omega
$$
when $p=\frac{n(n+q)}q$. Since both $\mu$ and $F_{p,q}^{(a)}(K_0,\cdot)$ are concentrated on $\Omega$, we reach the desired conclusion.
\end{proof}

\begin{remark}\label{rem:3-4}
It is clear from the proof that the convex body $K_0$ obtained in Theorem~\ref{thm:3-3} is a rescaling of $[h_0]$, that is, $K_0=c[h_0]$, where
$$
c=\left(\frac{2\int_\Omega h_0^p\,d\mu}{(n+q)\Phi_q([h_0])^{n/q}}\right)^{\frac{1}{\frac{n(n+q)}q-p}}>0
$$
if $p\neq\frac{n(n+q)}q$. If $p=\frac{n(n+q)}q$, then
$$
c=\left(\frac{2V([h_0])\int_\Omega h_0^p\,d\mu}{(n+q)\Phi_q([h_0])^{n/q}}\right)^{-1/n}>0.
$$
In fact, since $\operatorname{supp}\mu\subset\Omega$ and $\mu$ is not concentrated in any closed hemisphere, $\mu(\Omega)>0$ and $\Omega$ is not contained in any closed hemisphere. Combining these with $h_0\in C^+(\Omega)$, we obtain $\int_\Omega h_0^p\,d\mu>0$ and $[h_0]\in\mathcal K_o^n$. Hence, $V([h_0])>0$, and Lemma~\ref{lem:2-1} yields $\Phi_q([h_0])>0$.
\end{remark}

In the following discussion, we assume $p>0$ and take $\Omega = S^{n-1}$. Since $\Psi_{p,q}$ is homogeneous of degree $0$, the minimization problem \eqref{eq:3-6} is equivalent to
\begin{equation}\label{eq:3-8}
\inf\left\{\int_{S^{n-1}}h(v)^p\,d\mu(v):\Phi_q([h])=1,\ h\in C^+(S^{n-1})\right\}.
\end{equation}
By Lemma 2.1 and the $(n+q)$-homogeneity of $\Phi_q$, the admissible set in \eqref{eq:3-8} is nonempty, since it contains $\Phi_q(B)^{-\frac{1}{n+q}}h_B$. Next, we consider the case of finite discrete measures.

\begin{theorem}\label{thm:3-5}
Let $p>1$, $0\neq q>-1$, and
$$
\mu=\sum_{i=1}^{N}\alpha_i\delta_{\{v_i\}}
$$
be a finite discrete measure on $S^{n-1}$, where $\alpha_i>0$ and $v_i\in S^{n-1}$. Suppose $v_1,\ldots,v_N$ are distinct and not contained in any closed hemisphere. If the minimization problem
\begin{equation}\label{eq:3-9}
\inf\left\{\sum_{i=1}^{N}\alpha_i z_i^p:\Phi_q(P(z))=1,\ z=(z_1,\ldots,z_N)\in\operatorname{int}\mathbb R_+^N\right\},
\end{equation}
where $P(z)$ is defined as in \eqref{eq:2-8} with \(\Omega = \{v_1, \ldots, v_N\}\), has a solution $z^0 \in \operatorname{int} \mathbb R_+^N$, then there exists $P_0\in\mathcal P_o^n$ such that the following measure identities hold on $S^{n-1}$:
$$
F_{p,q}^{(a)}(P_0,\cdot)=\mu,\qquad
\text{when }~p\neq\frac{n(n+q)}q,
$$
$$
\frac{F_{p,q}^{(a)}(P_0,\cdot)}{V(P_0)}=\mu,\qquad
\text{when }~p=\frac{n(n+q)}q.
$$
\end{theorem}

\begin{proof}
Let $m_1$ and $m_2$ be the infima of \eqref{eq:3-8} and \eqref{eq:3-9}, respectively. We claim that $m_1$ $=m_2$. Indeed, for any $h\in C^+(S^{n-1})$ satisfying $\Phi_q([h])=1$, set $z_i=h(v_i)$. Then $z\in\operatorname{int}\mathbb R_+^N$. By \eqref{eq:2-7} and \eqref{eq:2-8}, we have \([h]\subset P(z)\). It follows from \eqref{eq:2-14} that $\Phi_q(P(z))\ge\Phi_q([h])$ $=1$. Take \mbox{$\lambda:=\Phi_q(P(z))^{-\frac{1}{n+q}}$}
$\in(0,1]$. Then $\lambda z\in\operatorname{int}\mathbb R_+^N$, and the homogeneity of $\Phi_q$ yields $\Phi_q(P(\lambda z))=1$. Thus, since $m_2$ is the infimum of \eqref{eq:3-9} and $\lambda\le1$, we get
$$
m_2
\le\sum_{i=1}^{N}\alpha_i(\lambda z_i)^p
=\lambda^p\sum_{i=1}^{N}\alpha_i \left(h(v_i)\right)^p
\le\sum_{i=1}^{N}\alpha_i \left(h(v_i)\right)^p
=\int_{S^{n-1}}h^p\,d\mu.
$$
Hence, since $h$ is arbitrary, we obtain $m_2\le m_1$. On the other hand, for any $z\in\operatorname{int}\mathbb R_+^N$ satisfying $\Phi_q(P(z))=1$, since $z_i>0$ and $v_1,\ldots,v_N$ are not contained in any closed hemisphere, we have $P(z)\in\mathcal P_o^n$. Thus, $h_{P(z)}\in C^+(S^{n-1})$, and the fact that $[h_{P(z)}]=P(z)$ yields $\Phi_q([h_{P(z)}])=1$. Combining these with $h_{P(z)}(v_i)\le z_i$ and $\alpha_i>0$, we obtain
$$
m_1\le\int_{S^{n-1}}h_{P(z)}^p\,d\mu
=\sum_{i=1}^{N}\alpha_i \left(h_{P(z)}(v_i)\right)^p
\le\sum_{i=1}^{N}\alpha_i z_i^p.
$$
Hence, the arbitrariness of $z$ yields $m_1\le m_2$. To sum up, $m_1=m_2$.

Let $z^0\in\operatorname{int}\mathbb R_+^N$ be a minimizer of \eqref{eq:3-9}. Since $h_{P(z^0)}\in C^+(S^{n-1})$ and $\Phi_q([h_{P(z^0)}])=1$, the inequalities $h_{P(z^0)}(v_i)\le z_i^0$ yield
$$
m_1
\le\int_{S^{n-1}}h_{P(z^0)}^p\,d\mu 
= \sum_{i=1}^{N}\alpha_i \left(h_{P(z^0)}(v_i)\right)^p
\le\sum_{i=1}^{N}\alpha_i(z_i^0)^p
=m_2=m_1.
$$
Therefore, $\int_{S^{n-1}}h_{P(z^0)}^p\,d\mu=m_1$, that is, $h_{P(z^0)}$ is a minimizer of \eqref{eq:3-8}. Finally, by the equivalence of \eqref{eq:3-6} and \eqref{eq:3-8}, $h_{P(z^0)}$ is also a minimizer of \eqref{eq:3-6} when $\Omega=S^{n-1}$. Hence, we reach the desired conclusion by Theorem~\ref{thm:3-3} and Remark~\ref{rem:3-4}.
\end{proof}

Let $\nu$ be an even finite Borel measure on $S^{n-1}$. Then $\nu$ is not concentrated on any great subsphere if and only if it is not concentrated in any closed hemisphere. Moreover, for any $f\in C(S^{n-1})$, we have
\begin{equation}\label{eq:3-10}
\int_{S^{n-1}}f(v)\,d\nu(v)
=
\int_{S^{n-1}}g(v)\,d\nu(v),
\end{equation}
where \emph{$g\in C_e(S^{n-1})$ is defined by} $g(v):=\frac{f(v)+f(-v)}2$. By the above facts, we obtain the corresponding conclusion of Theorem~\ref{thm:3-3} for even measures.

\begin{theorem}\label{thm:3-6}
Let $p>0$, $0\neq q>-1$, and $\mu$ be an even finite Borel measure on $S^{n-1}$ that is not concentrated on any great subsphere. If the minimization problem
\begin{equation}\label{eq:3-11}
\inf\left\{
\int_{S^{n-1}}h(v)^p\,d\mu(v):
\Phi_q([h])=1,\ h\in C_e^+(S^{n-1})
\right\}
\end{equation}
has a solution $h_0\in C_e^+(S^{n-1})$, then there exists $K_0\in\mathcal K_e^n$ such that the following measure identities hold on $S^{n-1}$:
$$
F_{p,q}^{(a)}(K_0,\cdot)=\mu(\cdot),
\qquad
\text{when }~p\neq\frac{n(n+q)}q,
$$
$$
\frac{F_{p,q}^{(a)}(K_0,\cdot)}{V(K_0)}
=\mu(\cdot),
\qquad
\text{when }~p=\frac{n(n+q)}q.
$$
\end{theorem}

\begin{proof}
For any $g\in C_e(S^{n-1})$, set $h_t:=h_0+tg$. Since $h_0>0$ on the compact set $S^{n-1}$, we obtain $h_t\in C_e^+(S^{n-1})$ for all sufficiently small $|t|$. By the homogeneity of $\Phi_q$ and the minimality of $h_0$, $h_0$ is also a minimizer of the functional $\Psi_{p,q}$ on $C_e^+(S^{n-1})$, where $\Psi_{p,q}$ is defined by \eqref{eq:3-5}. Note that the variational calculation leading to \eqref{eq:3-7} in the proof of Theorem~\ref{thm:3-3} remains valid for $p>0$. Combining this with $\Phi_q([h_0])=1$, we get
\begin{equation}\label{eq:3-12}
\int_{S^{n-1}}g(v)\,dF_q^{(a)}([h_0],v)
=
\frac{n+q}{2\int_{S^{n-1}}h_0(v)^p\,d\mu(v)}
\int_{S^{n-1}}g(v)h_0(v)^{p-1}\,d\mu(v).
\end{equation}
Since $[h_0]$ is origin-symmetric and both $h_0$ and $\mu$ are even, the measures on both sides of \eqref{eq:3-12} are even. Hence, by \eqref{eq:3-10}, \eqref{eq:3-12} remains valid for all $g\in$ $ C(S^{n-1})$. Combining this with \eqref{eq:2-21} and (2.24), we obtain
$$
F_{p,q}^{(a)}([h_0],\cdot)=\frac{n+q}{2\int_{S^{n-1}}h_0(v)^p\,d\mu(v)}\mu(\cdot)
$$
on $S^{n-1}$. Finally, note that positive rescaling preserves origin symmetry. Following the rescaling argument in Theorem~\ref{thm:3-3}, there exists $K_0\in\mathcal K_e^n$ satisfying the desired measure identities.
\end{proof}

\section{\texorpdfstring{The even $L_p$ fractional affine Minkowski problem when $p>0$ and $0\neq q>-1$}{The even Lp fractional affine Minkowski problem when p>0 and q not equal 0, q>-1}}

In this section, we solve the even $L_p$ fractional affine Minkowski problem when $p>0$ and $0\neq q>-1$.

\begin{theorem}\label{thm:4-1}
Let $p>0$ and $0\neq q>-1$. If $\mu$ is an even finite Borel measure on $S^{n-1}$ that is not concentrated on any great subsphere, then there exists a convex body $K\in\mathcal K_e^n$ such that
$$
F_{p,q}^{(a)}(K,\cdot)=\mu(\cdot),
\qquad
\text{when }~ p\neq\frac{n(n+q)}{q},
$$
$$
\frac{F_{p,q}^{(a)}(K,\cdot)}{V(K)}=\mu(\cdot),
\qquad
\text{when }~ p=\frac{n(n+q)}{q}.
$$
\end{theorem}

To prove Theorem~\ref{thm:4-1}, we follow the variational argument in \cite[Section~4]{Lp1} and make suitable modifications for the fractional affine setting. Consider the minimization problem
\begin{equation}\label{eq:4-1}
m_e:=\inf\left\{
\int_{S^{n-1}}h_K(v)^p\,d\mu(v):
\Phi_q(K)=1,\ K\in\mathcal K_e^n
\right\}.
\end{equation}
Since $\Phi_q(B) > 0$ by Lemma~\ref{lem:2-1} and $\Phi_q$ is homogeneous of degree $n + q$, a suitable rescaling of $B$ yields a feasible convex body for \eqref{eq:4-1}. Hence, $0 \leq m_e < \infty$.

\begin{lemma}\label{lem:4-2}
Let $p>0$ and $\mu$ be a finite Borel measure on $S^{n-1}$ that is not concentrated on any great subsphere. If $\delta_p(\mu)$ is defined by
\begin{equation}\label{eq:4-2}
\delta_p(\mu):=\min_{u\in S^{n-1}}\int_{S^{n-1}}|u\cdot v|^p\,d\mu(v),
\end{equation}
then $\delta_p(\mu)>0$.
\end{lemma}

\begin{proof}
Since $\mu$ is not concentrated on any great subsphere, the function
\begin{equation}\label{eq:4-3}
u\longmapsto\int_{S^{n-1}}|u\cdot v|^p\,d\mu(v)
\end{equation}
is strictly positive on $S^{n-1}$. Indeed, we argue by contradiction and assume that the function defined by \eqref{eq:4-3} vanishes at some $u_0\in S^{n-1}$. By the nonnegativity of the integrand and the fact that $p>0$, we have $u_0\cdot v=0$ for $\mu$-almost every $v\in S^{n-1}$. Thus, $\mu$ is concentrated on the great subsphere $u_0^\perp\cap S^{n-1}$, a contradiction.

Since $p>0$, the function $(u,v)\mapsto |u\cdot v|^p$ is uniformly continuous on the compact set $S^{n-1}\times S^{n-1}$. Fix $u_0\in S^{n-1}$. By the uniform continuity established above, for any $\varepsilon>0$, there exists $\delta>0$ such that, when $|u-u_0|<\delta$, we obtain
$$
\big||u\cdot v|^p-|u_0\cdot v|^p\big|
<
\frac{\varepsilon}{\mu(S^{n-1})}
$$
for all $v\in S^{n-1}$. Here, $0<\mu(S^{n-1})<\infty$ since $\mu$ is finite and not concentrated on any great subsphere. Moreover,
$$
\left|
\int_{S^{n-1}}|u\cdot v|^p\,d\mu(v)
-\int_{S^{n-1}}|u_0\cdot v|^p\,d\mu(v)
\right| \le
\int_{S^{n-1}}
\big||u\cdot v|^p-|u_0\cdot v|^p\big|
\,d\mu(v)
<\varepsilon.
$$
Hence, by the arbitrariness of $u_0$, the function defined by \eqref{eq:4-3} is continuous on $S^{n-1}$.

Combining the strict positivity and continuity of the function defined by \eqref{eq:4-3} with the compactness of $S^{n-1}$, we obtain the desired conclusion.
\end{proof}

\begin{lemma}\label{lem:4-3}
Under the assumptions of Lemma~\ref{lem:4-2}, let $K\in\mathcal K_e^n$ and $R(K):=\max_{x\in K}|x|$. Then
\begin{equation}\label{eq:4-4}
\int_{S^{n-1}}h_K(v)^p\,d\mu(v)\ge\delta_p(\mu)R(K)^p.
\end{equation}
In particular, if $\int_{S^{n-1}}h_K(v)^p\,d\mu(v)\le C$ for some constant $C>0$, then
\begin{equation}\label{eq:4-5}
K\subset\left(\frac{C}{\delta_p(\mu)}\right)^{1/p}B.
\end{equation}
\end{lemma}

\begin{proof}
By the compactness of $K$, there exists $u_0\in S^{n-1}$ such that $R(K)u_0\in K$. Thus, since $K$ is an origin-symmetric convex body, we have $[-R(K)u_0,R(K)u_0]\subset K$. This implies that $h_K(v) \ge h_{[-R(K)u_0, R(K)u_0]}(v) = R(K) |u_0\cdot v|$ for all $v\in S^{n-1}$. Since $p>0$, the definition of $\delta_p(\mu)$ yields
$$
\int_{S^{n-1}}h_K(v)^p\,d\mu(v)
\ge R(K)^p\int_{S^{n-1}}|u_0\cdot v|^p\,d\mu(v)
\ge R(K)^p\delta_p(\mu),
$$
which proves \eqref{eq:4-4}. Moreover, if $\int_{S^{n-1}}h_K(v)^p\,d\mu(v)\le C$, then $R(K) \le \left(\frac{C}{\delta_p(\mu)}\right)^{1/p}$ by \eqref{eq:4-4} and Lemma~\ref{lem:4-2}. Hence, \eqref{eq:4-5} follows from the definition of $R(K)$.
\end{proof}

\begin{lemma}\label{lem:4-4}
The infimum $m_e$ in \eqref{eq:4-1} is attained. More precisely, there exists a convex body $K_0\in\mathcal K_e^n$ satisfying $\Phi_q(K_0)=1$ such that
\begin{equation}\label{eq:4-6}
\int_{S^{n-1}}h_{K_0}(v)^p\,d\mu(v)=m_e.
\end{equation}
\end{lemma}

\begin{proof}
By the definition of $m_e$ in \eqref{eq:4-1}, we may take a minimizing sequence $(K_i)_{i\in\mathbb N}\subset\mathcal K_e^n$ satisfying $\Phi_q(K_i)=1$ such that
\begin{equation}\label{eq:4-7}
\lim_{i\to\infty}\int_{S^{n-1}}h_{K_i}(v)^p\,d\mu(v)=m_e.
\end{equation}
Since $m_e<\infty$, \eqref{eq:4-7} implies that the sequence $\left(\int_{S^{n-1}}h_{K_i}(v)^p\,d\mu(v)\right)_{i\in\mathbb N}$ is bounded. Thus, Lemma~\ref{lem:4-3} yields the uniform boundedness of $(K_i)_{i\in\mathbb N}$.

By the Blaschke selection theorem, there exists a subsequence $(K_{i_j})_{j\in\mathbb N}$ converging to a compact convex set $K_0$ in $\mathbb R^n$. Since $K_{i_j}=-K_{i_j}$ and $K_{i_j}\to K_0$, we get $K_0=-K_0$. Moreover, since $\Phi_q(K_{i_j})=1$, Lemma~\ref{lem:2-1} yields a constant $v_0>0$ such that $V(K_{i_j})\ge v_0$ for all $j\in\mathbb N$. Thus, by the continuity of volume, we have $V(K_0)\ge v_0>0$. Therefore, $K_0\in\mathcal K_e^n$. Furthermore, since $\Phi_q(K_{i_j})=1$ and $\Phi_q(K)$ is continuous in $K$, we obtain $\Phi_q(K_0)=1$.

Finally, since $K_{i_j}, K_0 \in K^n_e$ and $K_{i_j}\to K_0$, $h_{K_{i_j}}$ converges uniformly to $h_{K_0}$ on $S^{n-1}$, and there exists $M>0$ such that $0 < h_{K_{i_j}}, h_{K_0} < M$ for all sufficiently large $j$. Note that the function $t \to t^p$ is uniformly continuous on $[0,M]$ when $p>0$. Thus, $h_{K_{i_j}}^p$ converges uniformly to $h_{K_0}^p$ on $S^{n-1}$. Combining this with \eqref{eq:4-7} and the finiteness of $\mu$, we have
$$
\begin{aligned}
\left|
\int_{S^{n-1}}h_{K_0}(v)^p\,d\mu(v)-m_e
\right|
&=
\lim_{j\to\infty}
\left|
\int_{S^{n-1}}
\big(h_{K_0}(v)^p-h_{K_{i_j}}(v)^p\big)\,d\mu(v)
\right|\\
&\le
\lim_{j\to\infty}
\sup_{v\in S^{n-1}}
\left|h_{K_{i_j}}(v)^p-h_{K_0}(v)^p\right|
\mu(S^{n-1})=0,
\end{aligned}
$$
which proves \eqref{eq:4-6}.
\end{proof}

\begin{lemma}\label{lem:4-5}
Let $K_0$ be a minimizer of \eqref{eq:4-1} obtained in Lemma~\ref{lem:4-4}. Then $h_{K_0}\in C_e^+(S^{n-1})$ is a solution to the minimization problem \eqref{eq:3-11}.
\end{lemma}

\begin{proof}
For any $h\in C_e^+(S^{n-1})$ satisfying $\Phi_q([h])=1$, since $h$ is a strictly positive even continuous function, we have $[h]\in\mathcal K_e^n$. Thus, since $h_{[h]}\le h$, $p>0$, and $m_e$ is the infimum of \eqref{eq:4-1}, we obtain
$$
m_e\le\int_{S^{n-1}}h_{[h]}(v)^p\,d\mu(v)
\le\int_{S^{n-1}}h(v)^p\,d\mu(v).
$$
By the arbitrariness of $h$, $m_e$ is a lower bound for the minimization problem \eqref{eq:3-11}.

On the other hand, since $K_0$ is a minimizer of \eqref{eq:4-1} obtained in Lemma~\ref{lem:4-4}, we have $K_0 \in \mathcal K^n_e$, $\Phi_q(K_0)=1$, and $\int_{S^{n-1}}h_{K_0}(v)^p\,d\mu(v)=m_e$. The facts that $K_0\in\mathcal K_e^n$ and $[h_{K_0}]=K_0$ yield $h_{K_0}\in C_e^+(S^{n-1})$ and $\Phi_q([h_{K_0}])=1$. These imply that $h_{K_0}$ is a feasible function for the minimization problem \eqref{eq:3-11} and that its objective value equals the lower bound $m_e$. Hence, $h_{K_0}$ is a solution to the minimization problem \eqref{eq:3-11}.
\end{proof}

\begin{proof}[Proof of Theorem~\ref{thm:4-1}]
Lemmas~\ref{lem:4-4} and \ref{lem:4-5} yield the existence of a solution $h_{K_0} \in$ $C_e^+(S^{n-1})$ to the minimization problem \eqref{eq:3-11}. By Theorem~\ref{thm:3-6}, the desired result follows.
\end{proof}

Theorem~\ref{thm:1-1} follows from Theorem~\ref{thm:4-1} and the fact that $\frac{n(n+q)}{q}\notin(0,1)$.

\section{\texorpdfstring{The discrete $L_p$ fractional affine Minkowski problem when $p>1$ and $0\neq q>-1$}{The discrete Lp fractional affine Minkowski problem when p>1 and q not equal 0, q>-1}}

In this section, we solve the discrete $L_p$ fractional affine Minkowski problem when $p>1$ and $0\neq q>-1$, without assuming that the given measure $\mu$ is even.

\begin{theorem}\label{thm:5-1}
Let $p>1$ and $0\neq q>-1$. If $\mu$ is a finite discrete Borel measure on $S^{n-1}$ that is not concentrated in any closed hemisphere, then there exists a polytope $P\in\mathcal P_o^n$ such that
$$
F_{p,q}^{(a)}(P,\cdot)=\mu,
\qquad
\text{when }p\neq\frac{n(n+q)}q,
$$
$$
\frac{F_{p,q}^{(a)}(P,\cdot)}{V(P)}=\mu,
\qquad
\text{when }p=\frac{n(n+q)}q.
$$
\end{theorem}

We follow the variational argument in \cite[Section~5]{Lp1} and make suitable modifications for the fractional affine setting. To prove Theorem~\ref{thm:5-1}, we establish several preliminary lemmas. Write
\begin{equation}\label{eq:5-0-1}
\mu := \sum_{i=1}^N\alpha_i\delta_{\{v_i\}},
\end{equation}
where $\alpha_i>0$ and $v_i\in S^{n-1}$, with $v_1,\ldots,v_N$ distinct and not contained in any closed hemisphere. Throughout this section, for any \(z=(z_1,\ldots,z_N)\in\mathbb R_+^N\), we write
\begin{equation}\label{eq:5-0-2}
P(z):=\bigcap_{i=1}^{N}
\left\{x\in\mathbb R^n:x\cdot v_i\le z_i\right\},
\end{equation}
as in \eqref{eq:2-8}. We next show that the feasible set of the minimization problem \eqref{eq:3-9} is nonempty.

\begin{lemma}\label{lem:5-2}
Let
\begin{equation}\label{eq:5-1}
M:=\left\{z\in\operatorname{int}\mathbb R_+^N:\Phi_q(P(z))=1\right\}.
\end{equation}
Then $M\neq\emptyset$.
\end{lemma}

\begin{proof}
Set \(z^*:=(1,\ldots,1)\in\operatorname{int}\mathbb R_+^N\). By \eqref{eq:5-0-2} and the assumption on \(v_1,\ldots,v_N\), we have \(P(z^*)\in\mathcal P_o^n\). Thus, $V(P(z^*))>0$, and Lemma~\ref{lem:2-1} gives $\Phi_q(P(z^*))>0$. Set 
$$\lambda := \Phi_q(P(z^*))^{-1/(n+q)}>0.$$ 
Since $P(\lambda z^*)=\lambda P(z^*)$ and $\Phi_q$ is homogeneous of degree $n+q$, we have $\Phi_q(P(\lambda z^*))=1$. Hence, $\lambda z^*\in M$, and therefore $M\neq\emptyset$.
\end{proof}

We next consider a minimizing sequence for \eqref{eq:3-9} and show that it has a subsequence converging to a point in $\mathbb R_+^N$ that satisfies the normalization constraint and has an objective value equal to the infimum.

\begin{lemma}\label{lem:5-3}
For $z\in\mathbb R_+^N$, define
\begin{equation}\label{eq:5-2}
J(z):=\sum_{i=1}^N\alpha_i z_i^p.
\end{equation}
Let $m$ be the infimum of \eqref{eq:3-9}.  Then there exists $z^0\in\mathbb R_+^N$ such that
$$
\Phi_q(P(z^0))=1
\qquad\text{and}\qquad
J(z^0)=m.
$$
Moreover, $P_0:=P(z^0) \in \mathcal P^n$.
\end{lemma}

\begin{proof}
Consider a minimizing sequence $(z(k))_{k \in \mathbb N} \subset M$, where $M$ is defined in \eqref{eq:5-1}, such that $J(z(k))\to m$ as $k\to\infty$. By Lemma~\ref{lem:5-2} and the definition of $m$, we have $0\le m<\infty$, so ${(J(z(k)))}_{k \in \mathbb N}$ is bounded. Since $\alpha_i>0$ and $p>1$, it follows from \eqref{eq:5-2} that $z_i(k)$ is uniformly bounded for each $i=1,\ldots,N$. Hence, by the Bolzano--Weierstrass theorem, there exist a subsequence $(z(k_l))_{l \in \mathbb N}$ and $z^0\in\mathbb R_+^N$ such that $z(k_l)\to z^0$ as $l\to\infty$.

Set $P_0:=P(z^0)$. Since $P(z(k_l))\to P_0$ in the Hausdorff metric and $\Phi_q(P(z(k_l)))=1$, it follows from Lemma~\ref{lem:2-1} that there exists a constant $v_0>0$ such that $V(P(z(k_l)))\ge v_0$ for every $l$. Therefore, $V(P_0) = \lim_{l\to\infty} V(P(z(k_l)))\geq v_0>0$, which implies that $P_0 \in \mathcal P^n$. Finally, by the continuity of $\Phi_q$ and $J$,
$$\Phi_q(P_0)=\lim_{l\to\infty}\Phi_q(P(z(k_l)))=1	\quad \text{ and	} \quad J(z^0) = \lim_{l\to\infty} J(z(k_l))=m.$$
This completes the proof.
\end{proof}

\begin{lemma}\label{lem:5-4}
Let $z^0$ and $P_0$ be as in Lemma~\ref{lem:5-3}. If $o\in\partial P_0$, then there exists $i_0\in\{1,\ldots,N\}$ such that $z_{i_0}^0=0$, and $P_0$ has a facet $G$ (with positive $\mathcal H^{n-1}$-measure) with $v_{i_0}$ as its outer unit normal. Moreover,
$$
F_q^{(a)}(P_0,\{v_{i_0}\})>0.
$$
\end{lemma}

\begin{proof}
Since $P_0\in\mathcal P^n$ and $o\in\partial P_0$, there exists a facet $G$ of $P_0$ such that $o\in G$. Take $x\in\operatorname{relint}G$. Since $x\in\partial P_0$, by the definition of the Wulff shape in \eqref{eq:2-8}, there exists $i_0\in\{1,\ldots,N\}$ such that $x\cdot v_{i_0}=z_{i_0}^0$. Write $H_{i_0}:=\{y\in\mathbb R^n:y\cdot v_{i_0}=z_{i_0}^0\}$. For all $y\in G$, since $x\in\operatorname{relint}G$, there exist $w\in G$ and $t\in(0,1)$ such that $x=(1-t)y+tw$. By $x\cdot v_{i_0}=z_{i_0}^0$, we have
$$
0=(1-t)(z_{i_0}^0-y\cdot v_{i_0})+t(z_{i_0}^0-w\cdot v_{i_0}).
$$
Since $y,w\in P_0$ and $t\in(0,1)$, we get $y\cdot v_{i_0}=z_{i_0}^0$. Hence, $G\subseteq P_0\cap H_{i_0}$. Combining this with the fact that both $G$ and $P_0\cap H_{i_0}$ are $(n-1)$-dimensional faces of $P_0$, we obtain $G=P_0\cap H_{i_0}$. Hence, $G$ is a facet with $v_{i_0}$ as its outer unit normal. Moreover, since $o\in G\subset H_{i_0}$, we have $z_{i_0}^0=o\cdot v_{i_0}=0$.

Next, we prove that $F_q^{(a)}(P_0,\{v_{i_0}\})>0$. By \eqref{eq:2-20} and $q>-1$, we get
$$
F_q^{(a)}(P_0,\{v_{i_0}\})
\ge(q+1)\int_{\operatorname{relint}G}\widetilde V_q(P_0,S_qP_0,y)\,d\mathcal H^{n-1}(y).
$$
Here, since $v_{i_0}$ is an outer unit normal of $G$, we have $\operatorname{relint}G\subset\nu_{P_0}^{-1}(\{v_{i_0}\})$. Since $\dim G=n-1$, we obtain $\mathcal H^{n-1}(\operatorname{relint}G)>0$. Thus, it suffices to show that $\widetilde V_q(P_0,S_qP_0,y)>0$ for $\mathcal H^{n-1}$-almost every $y\in\operatorname{relint}G$. For every $y\in\operatorname{relint}G$, using $\nu_{P_0}(y)=v_{i_0}$ and \eqref{eq:2-6}, we have
$$
U_{i_0}:=\{u\in S^{n-1}:u\cdot v_{i_0}<0\}\subset\Lambda_{P_0,y}^+.
$$
Moreover, since $\operatorname{int}P_0\ne\varnothing$, \eqref{eq:2-13} yields $\rho_{S_qP_0}(u)>0$ for all $u \in S^{n-1}$. By \eqref{eq:2-5}, we have $\rho_{P_0,y}(u)>0$ for all $u\in U_{i_0}$. Combining these with $\mathcal H^{n-1}(U_{i_0})>0$ and \eqref{eq:2-16}, whose right-hand side is finite for $\mathcal H^{n-1}$-almost every $y\in\partial P_0$, we obtain
$$
\widetilde V_q(P_0,S_qP_0,y)
\ge\frac1n\int_{U_{i_0}}\rho_{P_0,y}(u)^q\rho_{S_qP_0}(u)^{n-q}\,du>0
$$
for $\mathcal H^{n-1}$-almost every $y\in\operatorname{relint}G$. This completes the proof.
\end{proof}

\begin{lemma}\label{lem:5-5}
Let $z^0$ be as in Lemma~\ref{lem:5-3}. Then $z^0\in\operatorname{int}\mathbb R_+^N$.
\end{lemma}

\begin{proof}
We argue by contradiction and assume that $J_0:=\{i:z_i^0=0\}\neq\varnothing$. By Lemma~\ref{lem:5-3}, $\operatorname{int}P_0\neq\varnothing$. It follows that $J_0\neq\{1,\ldots,N\}$. Indeed, if $J_0=\{1,\ldots,N\}$, since $v_1,\ldots,v_N$ are not contained in any closed hemisphere, $P_0=\{o\}$. This contradicts $\operatorname{int}P_0\neq\varnothing$. Thus, we can define
$$
a:=\frac{\sum_{i\in J_0}\alpha_i}{\sum_{i\notin J_0}\alpha_i}>0.
$$
Here, $\alpha_i>0$ for all \(i\) by \eqref{eq:5-0-1}, and $\sum_{i\notin J_0}\alpha_i\neq0$ since $J_0 \neq \{1, \ldots, N\}$. For sufficiently small $t>0$, let $z(t):=(z_1(t),\ldots,z_N(t))\in\operatorname{int}\mathbb R_+^N$, where
$$
z_i(t):=
\begin{cases}
t^{1/p},&i\in J_0,\\
\left[(z_i^0)^p-at\right]^{1/p},&i\notin J_0,
\end{cases}
$$
and define $P_t:=P(z(t))$. By \eqref{eq:5-2} and the choice of $a$, we obtain
\begin{equation}\label{eq:5-3}
J(z(t))
=\sum_{i\in J_0}\alpha_i t
+\sum_{i\notin J_0}\alpha_i\left[(z_i^0)^p-at\right]
=J(z^0)=m.
\end{equation}

By the continuity of $z(s)$, the Wulff shape $P_s$, and $\Phi_q$, $\Phi_q(P_s)$ is continuous in $s$ on $[0,t]$. When $t>0$ is sufficiently small, we have $z(s)\in\operatorname{int}\mathbb R_+^N$ for every $s\in(0,t]$. By Corollary~\ref{cor:3-2}, $\Phi_q(P_s)$ is differentiable in $s$ on $(0,t)$. Thus, the mean value theorem yields $\theta_t\in(0,t)$ such that
\begin{equation}\label{eq:5-4}
	\begin{aligned}
	&\quad~ \frac p2 \Phi_q(P_{\theta_t})^{\frac{n-q}{q}}
	\left(\frac{\Phi_q(P_t)-\Phi_q(P_0)}t\right)\\
	&=\sum_{i\in J_0}h_{P_{\theta_t}}(v_i)^{1-p}
	F_q^{(a)}(P_{\theta_t},\{v_i\})
	-a \sum_{i\notin J_0}h_{P_{\theta_t}}(v_i)^{1-p}
	F_q^{(a)}(P_{\theta_t},\{v_i\})\\
	& \geq t^{\frac{1-p}p} \sum_{i\in J_0}
	F_q^{(a)}(P_{\theta_t},\{v_i\})
	-a \sum_{i\notin J_0}h_{P_{\theta_t}}(v_i)^{1-p}
	F_q^{(a)}(P_{\theta_t},\{v_i\}).
	\end{aligned}
\end{equation}
Here, the inequality follows from $p>1$, and $\Phi_q(P_{\theta_t})\in(\frac12,\frac32)$ for all sufficiently small $t>0$ since $\Phi_q(P_s)\to\Phi_q(P_0)=1$ as $s\to0^+$.

Since $J_0\neq\varnothing$, we have $o\in\partial P_0$. By Lemma~\ref{lem:5-4}, there exists $i_0\in J_0$ such that $F_q^{(a)}(P_0,\{v_{i_0}\}) $ $>0$. Since both $F_q^{(a)}(P_{\theta_t},\cdot)$ and $F_q^{(a)}(P_0,\cdot)$ are supported on the fixed finite set $\{v_1,\ldots,v_N\}$, Theorem~\ref{thm:2-7} yields, for all sufficiently small $t>0$,
$$
F_q^{(a)}(P_{\theta_t},\{v_{i_0}\})
\ge\frac12F_q^{(a)}(P_0,\{v_{i_0}\})>0.
$$
For every $i\notin J_0$, when $F_q^{(a)}(P_{\theta_t},\{v_i\})>0$, \eqref{eq:2-22} yields $h_{P_{\theta_t}}(v_i)=z_i(\theta_t)\to z_i^0>0$ as $t\to0^+$. Thus, there exists $c_0>0$ such that, when $t>0$ is sufficiently small, $h_{P_{\theta_t}}(v_i)\ge c_0$ for every $i\notin J_0$ satisfying $F_q^{(a)}(P_{\theta_t},\{v_i\})>0$. Combining these facts with \eqref{eq:2-23} and \eqref{eq:5-4}, we obtain
\begin{equation}\label{eq:5-5}
\begin{aligned}
	&\quad~ \frac p2 \Phi_q(P_{\theta_t})^{\frac{n-q}{q}}
	\left(\frac{\Phi_q(P_t)-\Phi_q(P_0)}t\right)\\
	& \geq t^{\frac{1-p}p}
	F_q^{(a)}(P_{\theta_t},\{v_{i_0}\})
	-a c_0^{-p} \sum_{\substack{i\notin J_0 \\ F_q^{(a)}(P_{\theta_t},\{v_{i}\}) > 0}}h_{P_{\theta_t}}(v_i)
	F_q^{(a)}(P_{\theta_t},\{v_i\})\\
	& \geq  \left(\frac12
	F_q^{(a)}(P_0,\{v_{i_0}\}) \right) t^{\frac{1-p}p} 
	-a c_0^{-p} \frac{n+q}{2}
	\Phi_q(P_{\theta_t})^{n/q}\\
	& > 0,
\end{aligned}
\end{equation}
when $t>0$ is sufficiently small. Here, the last inequality uses the fact that $\Phi_q(P_{\theta_t})\in(\frac12,\frac32)$ for all sufficiently small $t>0$.

Therefore, there exists $t_0>0$ such that $\Phi_q(P_{t_0})>\Phi_q(P_0)=1$  by \eqref{eq:5-5}. Let
$$\lambda_{t_0}:=\Phi_q(P_{t_0})^{-\frac1{n+q}}\in(0,1) 	\qquad \text{and} \qquad	 \bar z(t_0):=\lambda_{t_0}z(t_0)\in\operatorname{int}\mathbb R_+^N.$$
By the $(n+q)$-homogeneity of $\Phi_q$, we have $\Phi_q(P(\bar z(t_0)))=1$. Therefore, by the definition of $M$ in \eqref{eq:5-1}, $\bar z(t_0)\in M$. On the other hand, by \eqref{eq:5-3} and the $p$-homogeneity of $J$, we obtain
$$
J(\bar z(t_0))
=\lambda_{t_0}^pJ(z(t_0))
=\lambda_{t_0}^pm<m.
$$
Here, $m>0$ since $J_0\neq\{1,\ldots,N\}$ and $\alpha_i>0$. This contradicts the fact that \(m\) is the infimum of \eqref{eq:3-9}. Hence, $J_0=\varnothing$. It follows that $z^0\in\operatorname{int}\mathbb R_+^N$.
\end{proof}

\begin{proof}[Proof of Theorem~\ref{thm:5-1}]
By Lemmas~\ref{lem:5-3} and \ref{lem:5-5}, the minimization problem \eqref{eq:3-9} admits a minimizer $z^0\in\operatorname{int}\mathbb R_+^N$. The desired result now follows from Theorem~\ref{thm:3-5}.
\end{proof}

\section{\texorpdfstring{The $L_p$ fractional affine Minkowski problem for general measures when $p>1$ and $0\neq q>-1$}{The Lp fractional affine Minkowski problem for general measures when p>1 and q not equal 0, q>-1}}

In this section, we establish the existence of solutions to the $L_p$ fractional affine Minkowski problem for general measures when $p>1$ and $0\neq q>-1$, without assuming that the given measure $\mu$ is discrete or even.

\begin{theorem}\label{thm:6-1}
Let $p>1$ and $0\neq q>-1$. If $\mu$ is a finite Borel measure on $S^{n-1}$ that is not concentrated in any closed hemisphere, then there exists a convex body $K\in\mathcal K^n$ with support function $h_K\geq0$ such that
$$
dF_q^{(a)}(K,\cdot)=h_K^{p-1}\,d\mu,
\qquad\text{when } p\neq\frac{n(n+q)}q,
$$
$$
\frac{dF_q^{(a)}(K,\cdot)}{V(K)}=h_K^{p-1}\,d\mu,
\qquad\text{when } p=\frac{n(n+q)}q.
$$

\end{theorem}

\begin{theorem}\label{thm:6-2}
Under the assumptions of Theorem~\ref{thm:6-1}, suppose further that $p\geq n$. Then the convex body $K$ obtained in that theorem belongs to $\mathcal K_o^n$. In particular,
$$
F_{p,q}^{(a)}(K,\cdot)=\mu(\cdot),
\qquad\text{when } p\neq\frac{n(n+q)}q,
$$
$$
\frac{F_{p,q}^{(a)}(K,\cdot)}{V(K)}=\mu(\cdot),
\qquad\text{when } p=\frac{n(n+q)}q.
$$
\end{theorem}

To prove Theorem~\ref{thm:6-1}, we follow the approximation argument in \cite[Section~6]{Lp1} and make suitable modifications for the fractional affine setting. For every finite Borel measure $\nu$ on $S^{n-1}$, write
\begin{equation}\label{eq:6-1}
\eta(\nu):=\min_{u\in S^{n-1}}\int_{S^{n-1}}\max\{u\cdot v,0\}\,d\nu(v).
\end{equation}
Here, since the function
\begin{equation}\label{eq:6-2}
f_\nu(u):= \int_{S^{n-1}}\max\{u\cdot v,0\} \,d\nu(v)
\end{equation}
is continuous on the compact sphere $S^{n-1}$, the minimum in \eqref{eq:6-1} is attained.

\begin{lemma}\label{lem:6-3}
Let $(\mu_i)_{i\in\mathbb N}$ be a sequence of finite Borel measures on $S^{n-1}$ converging weakly to a finite Borel measure $\mu$. Then $f_{\mu_i}$ converges uniformly to $f_\mu$ on $S^{n-1}$ as $i\to\infty$, where $f_\nu$ is defined by \eqref{eq:6-2}.
\end{lemma}

\begin{proof}
Since $\mu_i$ converges weakly to $\mu$, we have $\mu_i(S^{n-1})\to\mu(S^{n-1})$ and $f_{\mu_i}(u)\to f_\mu(u)$ for all $u\in S^{n-1}$. Thus, there exists a constant $C>0$ such that $\mu_i(S^{n-1})\le C$ for all $i\in\mathbb N$. For each $u,w\in S^{n-1}$, by the 1-Lipschitz property of the function $t\mapsto\max\{t,0\}$, we obtain
\begin{equation}\label{eq:6-3}
\begin{aligned}
|f_{\mu_i}(u)-f_{\mu_i}(w)|
&\le \int_{S^{n-1}}|\max\{u\cdot v,0\}-\max\{w\cdot v,0\}|\,d\mu_i(v)\\
&\le \int_{S^{n-1}}|(u-w)\cdot v|\,d\mu_i(v)\\
&\le C|u-w|.
\end{aligned}
\end{equation}
Letting $i\to\infty$ in \eqref{eq:6-3} and using the pointwise convergence of $f_{\mu_i}$ to $f_\mu$, we obtain
\begin{equation}\label{eq:6-4}
|f_\mu(u)-f_\mu(w)|\le C|u-w|
\end{equation}
for all $u,w\in S^{n-1}$.

For any $\varepsilon>0$, set $\delta=\frac{\varepsilon}{3C}$. By the compactness of $S^{n-1}$, there exist finitely many points $u_1,\ldots,u_N\in S^{n-1}$ such that
\begin{equation}\label{eq:6-5}
S^{n-1}=\bigcup_{j=1}^{N}\bigl(B(u_j,\delta)\cap S^{n-1}\bigr).
\end{equation}
For each $j=1,\ldots,N$, by the pointwise convergence of $f_{\mu_i}$ to $f_\mu$, there exists $i_j\in\mathbb N$ such that
\begin{equation}\label{eq:6-6}
|f_{\mu_i}(u_j)-f_\mu(u_j)|<\frac{\varepsilon}{3}
\end{equation}
when $i\ge i_j$. Take $i_0=\max\{i_1,\ldots,i_N\}$. Then, when $i\ge i_0$, for every $u\in S^{n-1}$, there exists $j_0\in\{1,\ldots,N\}$ such that $|u-u_{j_0}|<\delta$. By \eqref{eq:6-3}, \eqref{eq:6-4} and \eqref{eq:6-6}, we get
\begin{equation}\label{eq:6-7}
\begin{aligned}
|f_{\mu_i}(u)-f_\mu(u)|
&\le |f_{\mu_i}(u)-f_{\mu_i}(u_{j_0})|
+|f_{\mu_i}(u_{j_0})-f_\mu(u_{j_0})| 
+|f_\mu(u_{j_0})-f_\mu(u)|\\
&<2C\delta+\frac{\varepsilon}{3}
=\varepsilon.
\end{aligned}
\end{equation}
Hence, $f_{\mu_i}$ converges uniformly to $f_\mu$ on $S^{n-1}$.
\end{proof}

\begin{corollary}\label{cor:6-4}
Under the assumptions of Lemma~\ref{lem:6-3}, if $\mu$ is not concentrated in any closed hemisphere, then
$$
\eta(\mu_i)\geq\frac12\eta(\mu)>0
$$
for all sufficiently large $i$, where $\eta$ is defined by \eqref{eq:6-1}.
\end{corollary}

\begin{proof}
Since $\mu$ is not concentrated in any closed hemisphere, $f_\mu(u)>0$ for all $u \in S^{n-1}$, where $f_\mu$ is defined by \eqref{eq:6-2}. By the continuity of $f_\mu$ on the compact sphere $S^{n-1}$, $\eta(\mu)=\min_{u\in S^{n-1}}f_\mu(u)>0$. Hence, when $i$ is sufficiently large, we obtain
$$
\eta(\mu_i)=\min_{u\in S^{n-1}}f_{\mu_i}(u)\ge\min_{u\in S^{n-1}}f_\mu(u)-\sup_{u\in S^{n-1}}|f_{\mu_i}(u)-f_\mu(u)|\ge\frac12\eta(\mu)>0.
$$
Here, the last inequality follows from Lemma~\ref{lem:6-3}, since $\sup_{u\in S^{n-1}}|f_{\mu_i}(u)-f_\mu(u)|\le\frac12\eta(\mu)$ for all sufficiently large $i$.
\end{proof}

\begin{proof}[Proof of Theorem~\ref{thm:6-1}]
Choose a sequence of discrete measures $(\mu_i)_{i\in\mathbb N}$ such that $\mu_i$ converges weakly to $\mu$. Combining the assumption that $\mu$ is not concentrated in any closed hemisphere with Corollary~\ref{cor:6-4}, after discarding finitely many terms, we may assume that each $\mu_i$ is not concentrated in any closed hemisphere. Thus, by Lemmas~\ref{lem:5-3} and \ref{lem:5-5}, for every $i\in\mathbb N$, the minimization problem \eqref{eq:3-9} has a solution $z^{(i)}\in\operatorname{int}\mathbb R_+^{N_i}$ with $P_i:=P(z^{(i)})\in\mathcal P_o^n$ and $\Phi_q(P_i)=1$. By the proof of Theorem~\ref{thm:3-5} and the equivalence of \eqref{eq:3-6} and \eqref{eq:3-8}, $h_{P_i}$ is a solution to \eqref{eq:3-8} and also to \eqref{eq:3-6} with $\Omega=S^{n-1}$. Thus, by \eqref{eq:3-7} and $\Phi_q(P_i)=1$, we obtain
\begin{equation}\label{eq:6-8}
dF_q^{(a)}(P_i,\cdot)
=\frac{n+q}{2J_i}h_{P_i}^{p-1}\,d\mu_i,
\end{equation}
where $J_i:=\int_{S^{n-1}}h_{P_i}(v)^p\,d\mu_i(v)>0$. By Lemma 2.1 and the \((n+q)\)-homogeneity of $\Phi_q$, we may fix $P\in\mathcal P_o^n$ satisfying $\Phi_q(P)=1$. Since $h_{P_i}$ is a solution to \eqref{eq:3-8}, $h_P\in C^+(S^{n-1})$, and $\mu_i\rightharpoonup\mu$, there exists a constant $C_0>0$ such that
\begin{equation}\label{eq:6-9}
J_i=\int_{S^{n-1}}h_{P_i}(v)^p\,d\mu_i(v)
\le\int_{S^{n-1}}h_P(v)^p\,d\mu_i(v)
\le C_0
\end{equation}
for every $i\in\mathbb N$.

For each $i\in\mathbb N$, set $M_i:=\max_{u\in S^{n-1}}h_{P_i}(u)$. By the Cauchy–Schwarz inequality and $P_i \in \mathcal P^n_o$, we have $M_i=\max_{x\in P_i}|x|$. Furthermore, there exists $u_i\in S^{n-1}$ such that $M_i u_i\in\partial P_i$. Combining this with $o\in\operatorname{int}P_i$ and the convexity of $P_i$, we obtain $[o,M_i u_i]\subset P_i$ and
$$
h_{P_i}(v)\ge h_{[o,M_i u_i]}(v)
=M_i\max\{u_i\cdot v,0\}
$$
for every $v\in S^{n-1}$. By Corollary~\ref{cor:6-4}, for all sufficiently large $i$,
\begin{equation}\label{eq:6-10}
\int_{S^{n-1}}h_{P_i}(v)\,d\mu_i(v)
\ge M_i f_{\mu_i}(u_i)
\ge M_i\eta(\mu_i)
\ge\frac12M_i\eta(\mu)>0.
\end{equation}
Therefore, by Hölder's inequality, \eqref{eq:6-9}, and the fact that $\mu_i(S^{n-1})\to\mu(S^{n-1})$, for all sufficiently large $i$, we obtain
\begin{equation}\label{eq:6-11}
\frac{\eta(\mu)}2M_i
\le\int_{S^{n-1}}h_{P_i}(v)\,d\mu_i(v)
\le\mu_i(S^{n-1})^{1/p'}J_i^{1/p}
\le\bigl(\mu(S^{n-1})+1\bigr)^{1/p'}C_0^{1/p},
\end{equation}
where $p'$ is the Hölder conjugate exponent of $p$, that is, $\frac1p+\frac1{p'}=1$. Since $\eta(\mu)>0$ and $\mu$ is finite, \eqref{eq:6-11} and the definition of $M_i$ yield the uniform boundedness of $(P_i)_{i\in\mathbb N}$. Hence, by the Blaschke selection theorem, there exists a subsequence $(P_{i_j})_{j\in\mathbb N}$ converging to a compact convex set $K_0$ in $\mathbb R^n$. By Lemma~\ref{lem:2-1} and $\Phi_q(P_i)=1$, there exists a constant $v_0>0$ such that $V(P_i)\ge v_0$ for every $i\in\mathbb N$. Thus, the continuity of volume yields $V(K_0)\ge v_0$ and $K_0\in\mathcal K^n$. Since $o\in\operatorname{int}P_i$ and $P_{i_j}\to K_0$, we have $o\in K_0$ and $h_{K_0}\ge0$.

Note that $v_0\le V(P_i)\le V(M_iB)=\omega_nM_i^n$, where $\omega_n$ denotes the volume of the $n$-dimensional unit ball. Thus, by \eqref{eq:6-10}, for all sufficiently large $i$,
$$
\int_{S^{n-1}}h_{P_i}(v)\,d\mu_i(v)
\ge\left(\frac{v_0}{\omega_n}\right)^{1/n}
\frac{\eta(\mu)}2>0.
$$
Applying Hölder's inequality again and using $p>1$, we have
\begin{equation}\label{eq:6-12}
\begin{aligned}
J_i
&\ge\mu_i(S^{n-1})^{1-p}
\left(\int_{S^{n-1}}h_{P_i}(v)\,d\mu_i(v)\right)^p\\
&\ge\bigl(\mu(S^{n-1})+1\bigr)^{1-p}
\left[\left(\frac{v_0}{\omega_n}\right)^{1/n}
\frac{\eta(\mu)}2\right]^p
=:c_0>0.
\end{aligned}
\end{equation}
Hence, by \eqref{eq:6-9} and \eqref{eq:6-12}, the sequence ${(J_{i_j})}_{j \in \mathbb N}$ has a subsequence ${(J_{i_{j_k}})}_{k \in \mathbb N}$ converging to a constant $J_0\in[c_0,C_0]$. Since $P_{i_{j_k}}\to K_0$, we have $h_{P_{i_{j_k}}}\to h_{K_0}$ uniformly on $S^{n-1}$. Combining these with Theorem~\ref{thm:2-7}, $p>1$, $\mu_{i_{j_k}}\rightharpoonup\mu$, and $h_{K_0} \in C(S^{n-1})$, we obtain from \eqref{eq:6-8} that
\begin{equation}\label{eq:6-13}
dF_q^{(a)}(K_0,\cdot)
=\frac{n+q}{2J_0}h_{K_0}^{p-1}\,d\mu.
\end{equation}
Finally, by the homogeneities of $F_q^{(a)}(K,\cdot)$, $h_K$, and $V(K)$ in $K$, we may rescale $K_0$ to obtain a convex body $K\in\mathcal K^n$ with nonnegative support function satisfying the desired measure equation.
\end{proof}

When $p\ge n$, we may further show that the convex body obtained in Theorem~\ref{thm:6-1} contains the origin in its interior. To this end, we need the following two lemmas. The proof of the first lemma follows the argument in \cite[Lemma~6.3]{Lp1}, with the additional step of establishing uniform positive upper and lower bounds for $\rho_{S_qK_i}^{n-q}$ in the fractional affine setting.

\begin{lemma}\label{lem:6-5}
Let $0\neq q>-1$ and $K_i,K\in\mathcal K^n$. If $K_i$ converge to $K$ in the Hausdorff metric, then there exist $c=c(n,q,K)>0$ and $i_0\in\mathbb N$ such that, when $i\ge i_0$, we have
\begin{equation}\label{eq:6-14}
\widetilde V_q(K_i,S_qK_i,z)\ge c
\end{equation}
for $\mathcal H^{n-1}$-almost every $z\in\partial K_i$.
\end{lemma}

\begin{proof}
Take $x_0\in\operatorname{int}K$. Since $K_i$ converge to $K$, there exists $i_1\in\mathbb N$ such that $x_0\in\operatorname{int}K_i$ for all $i\ge i_1$. By Lemma~\ref{lem:2-2} and the translation invariance of $\mathcal H^{n-1}$, translating both $K$ and $K_i$ by $-x_0$ does not affect the desired conclusion. Thus, we retain the same notation and may assume that $K_i,K\in\mathcal K_o^n$ for all $i\ge i_1$. Since $o\in\operatorname{int}K$ and $K$ is compact, there exist $R_0>r_0>0$ such that $r_0B\subset K\subset R_0B$. Set $r:=r_0/2$ and $R:=R_0+1$. The convergence $K_i \to K$ yields an index $i_2\ge i_1$ such that
\begin{equation}\label{eq:6-15}
rB\subset K_i\subset RB
\end{equation}
for all $i\ge i_2$. Note that the choices of $r$ and $R$ depend only on $K$.

Next, we show that $\rho_{S_qK_i}$ has uniform positive upper and lower bounds. By \eqref{eq:6-15}, for every $i\ge i_2$, $u\in S^{n-1}$, and $y\in u^\perp$, we obtain
\begin{equation}\label{eq:6-16}
X_{rB}(y,u)\le X_{K_i}(y,u)\le X_{RB}(y,u).
\end{equation}
For any $t>0$, applying \eqref{eq:2-13} and using polar coordinates in $u^\perp$, we obtain
\begin{equation}\label{eq:6-17}
\begin{aligned}
\rho_{S_q(tB)}(u)^q
&=\int_{u^\perp}X_{tB}(y,u)^{q+1}\,d\mathcal H^{n-1}(y)\\
&=2^{q+1}\mathcal H^{n-2}(S^{n-2})
\int_0^t(t^2-s^2)^{\frac{q+1}{2}}s^{n-2}\,ds\\
&=c_{n,q}t^{n+q},
\end{aligned}
\end{equation}
where $X_{tB}(y,u)=2\sqrt{t^2-|y|^2}$ for all $y\in u^\perp$ satisfying $|y|\le t$, $X_{tB}(y,u)=0$ otherwise, and 
$$
0<c_{n,q}:=2^{q+1}\mathcal H^{n-2}(S^{n-2})
\int_0^1(1-s^2)^{\frac{q+1}{2}}s^{n-2}\,ds \leq  \frac{2^{q+1}\mathcal H^{n-2}(S^{n-2})}{n-1} < \infty
$$
since $n \geq 2$ and $q>-1$. Set $m:=$ $c_{n,q}^{1/q}\min\{r^{\frac{n+q}{q}},R^{\frac{n+q}{q}}\}$ and $M:=c_{n,q}^{1/q}\max\{r^{\frac{n+q}{q}},R^{\frac{n+q}{q}}\}$. By \eqref{eq:2-13}, \eqref{eq:6-16}, \eqref{eq:6-17}, and the fact that $0\neq q>-1$, we obtain
\begin{equation}\label{eq:6-18}
0<m\le\rho_{S_qK_i}(u)\le M<\infty
\end{equation}
for all $i\ge i_2$ and $u\in S^{n-1}$. Note that the choices of $m$ and $M$ depend only on $n$, $q$, $r$, and $R$.

Fix $i\ge i_2$ and $z\in\partial K_i$. By \eqref{eq:6-15}, we have $r\le |z|\le R$. Set $\alpha_0:=\arcsin\frac{r}{2R}\in(0,\frac{\pi}{6}]$ and consider the spherical cap
$$
U_z:=\left\{u\in S^{n-1}:
\angle\left(u,-\frac{z}{|z|}\right)\le\alpha_0
\right\}.
$$
Since $\alpha_0>0$, the spherical cap $U_z$ has positive spherical measure. By the rotational invariance of spherical measure, there exists a constant $m_0>0$ depending only on $n,r$, and $R$ such that
\begin{equation}\label{eq:6-19}
\mathcal H^{n-1}(U_z)=m_0
\end{equation}
for all $i\ge i_2$ and $z\in\partial K_i$. For every $u\in U_z$, set $\alpha_u:=\angle(u,-z/|z|)$ and $t_u:=-z\cdot u$. Since $|u|=1$, $|z|\le R$, and $\alpha_u\le\alpha_0$, we obtain
$$
|z+t_uu|^2
=|z|^2\sin^2\alpha_u
\le R^2\sin^2\alpha_0
=\frac{r^2}{4}.
$$
This implies that $z+t_uu\in(r/2)B\subset K_i$. Thus, since $\alpha_u\le\alpha_0\le\frac{\pi}{6}$ and $|z|\ge r>0$, for all $u\in U_z$, we get
\begin{equation}\label{eq:6-20}
\rho_{K_i,z}(u)\ge t_u
=|z|\cos\alpha_u
\ge\frac{\sqrt3}{2}r>0
\quad\text{and}\quad
U_z\subset\Lambda_{K_i,z}^+.
\end{equation}
On the other hand, for any $u\in U_z$, the inclusion $K_i\subset RB$ yields
\begin{equation}\label{eq:6-21}
\rho_{K_i,z}(u)\le\operatorname{diam}(K_i)\le2R.
\end{equation}

To sum up, set
$$
c_1:=\min\left\{
\left(\frac{\sqrt3}{2}r\right)^q,(2R)^q
\right\}>0,
\qquad
c_2:=\min\{m^{n-q},M^{n-q}\}>0.
$$
By \eqref{eq:6-18}, \eqref{eq:6-20}, and \eqref{eq:6-21}, we have $\rho_{K_i,z}(u)^q\ge c_1$ and $\rho_{S_qK_i}(u)^{n-q}\ge c_2$ for every $u\in U_z$. Combining this with \eqref{eq:2-16}, whose right-hand side is finite for $\mathcal H^{n-1}$-almost every $z\in\partial K_i$, when $i\ge i_2$, we obtain
$$
\widetilde V_q(K_i,S_qK_i,z)
\ge\frac1n\int_{U_z}
\rho_{K_i,z}(u)^q\rho_{S_qK_i}(u)^{n-q}\,du
\ge\frac{m_0}{n}c_1c_2>0
$$
for $\mathcal H^{n-1}$-almost every $z\in\partial K_i$. Take $i_0:=i_2$ and $c:=\frac{m_0}{n}c_1c_2$. Then the choice of $c$ depends only on $n,q,r$, and $R$. Hence, we reach the desired conclusion.
\end{proof}

The following lemma is extracted from the argument in \cite[Section~4]{L28}.

\begin{lemma}\label{lem:6-6}
Let $p\geq n$. Suppose that $P_i\in\mathcal P_o^n$ and $P_i\to K\in\mathcal K^n$ in the Hausdorff metric. If there exists a constant $c>0$ such that
\begin{equation}\label{eq:6-22}
\int_{S^{n-1}}h_{P_i}(v)^{1-p}\,dS_{n-1}(P_i,v)<c
\end{equation}
for every $i\in\mathbb N$, then $K$ contains the origin in its interior.
\end{lemma}

\begin{proof}[Proof of Theorem~\ref{thm:6-2}]
Recall the subsequences $(P_{i_{j_k}})_{k\in\mathbb N} \subset \mathcal P^n_o$, $(\mu_{i_{j_k}})_{k\in\mathbb N}$, and $(J_{i_{j_k}})_{k\in\mathbb N}$  $\subset [c_0,C_0]$ $(c_0 > 0)$ obtained in the proof of Theorem~\ref{thm:6-1}. They satisfy
\begin{equation}\label{eq:6-23}
\begin{gathered}
P_{i_{j_k}}\to K_0\in\mathcal K^n,\quad
\mu_{i_{j_k}}\rightharpoonup\mu,\quad
J_{i_{j_k}}\to J_0>0, ~
\text{and} ~
dF_q^{(a)}(P_{i_{j_k}},\cdot)
=\frac{n+q}{2J_{i_{j_k}}}
h_{P_{i_{j_k}}}^{p-1}\,d\mu_{i_{j_k}}.
\end{gathered}
\end{equation}
For simplicity, we relabel these subsequences as $P_i$, $\mu_i$, and $J_i$, respectively.

By \eqref{eq:2-24} and \eqref{eq:6-23}, there exists a constant $C_1>0$ such that
\begin{equation}\label{eq:6-24}
F_{p,q}^{(a)}(P_i,S^{n-1})
=\frac{n+q}{2J_i}\mu_i(S^{n-1})
<C_1
\end{equation}
for all sufficiently large $i$. On the other hand, since $q+1>0$ and $h_{P_i}>0$, combining \eqref{eq:2-20} with Lemma~\ref{lem:6-5} yields a constant $c=c(n,q,K_0)>0$ such that
$$
\begin{aligned}
F_{p,q}^{(a)}(P_i,S^{n-1})
&=(q+1)\int_{\partial P_i}
\widetilde V_q(P_i,S_qP_i,z)
h_{P_i}(\nu_{P_i}(z))^{1-p}
\,d\mathcal H^{n-1}(z)\\
&\ge(q+1)c
\int_{S^{n-1}}
h_{P_i}(v)^{1-p}\,dS_{n-1}(P_i,v)
\end{aligned}
$$
for all sufficiently large $i$. Thus, by \eqref{eq:6-24}, we have
$$
\int_{S^{n-1}}
h_{P_i}(v)^{1-p}\,dS_{n-1}(P_i,v)
\le
\frac{C_1}{(q+1)c}.
$$
Hence, after discarding finitely many terms, Lemma~\ref{lem:6-6} yields $K_0\in\mathcal K_o^n$.

By the proof of Theorem~\ref{thm:6-1}, the convex body $K$ obtained in that theorem is a positive rescaling of $K_0$. Hence, $K\in\mathcal K_o^n$. This completes the proof.
\end{proof}

Finally, combining Theorems~\ref{thm:5-1}, \ref{thm:6-1}, and \ref{thm:6-2}, we obtain Theorem~\ref{thm:1-2}.

\section*{Acknowledgement}
The author is grateful to Dongmeng Xi for proposing the problem studied in this paper, for his timely guidance in identifying new directions at critical stages of the research, and for his careful reading of the manuscript.

\section*{Funding}
This work was supported by the National Natural Science Foundation of China (Grant No. 12322103).

\bibliographystyle{affineabbrvnat}
\bibliography{references}

\end{document}